\documentclass[11pt,reqno]{amsart}
\usepackage{amsmath, amsthm, amscd, amsfonts, amssymb, graphicx, color,mathrsfs}
\usepackage{enumitem}
\usepackage[bookmarksnumbered, colorlinks, plainpages]{hyperref}
\allowdisplaybreaks[1]
\usepackage{tikz-cd}
\theoremstyle{plain}
\newtheorem{theorem}{Theorem}[section]
\newtheorem{lemma}[theorem]{Lemma}
\newtheorem{proposition}[theorem]{Proposition}

\theoremstyle{definition}
\newtheorem{definition}[theorem]{Definition}

\theoremstyle{remark}
\newtheorem{remark}[theorem]{Remark}
\newtheorem{example}[theorem]{Example}

\numberwithin{equation}{section}

\begin{document}

\author{Jianmin Chen}
\address{Cj: School of Mathematical Sciences, Xiamen University, 361005 Xiamen,  China.}
\email{chenjianmin@xmu.edu.cn}

\author{Jian Wu}
\address{Wj: School of Mathematical Sciences, Xiamen University, 361005 Xiamen,  China.}
\email{1357930536@qq.com}


\setcounter{page}{1}


\centerline{}

\centerline{}


\title[Separable Descent and Equivariant Extriangulated Categories]{Separable Descent and Equivariant Extriangulated Categories}







\date{December 19, 2026
}

\begin{abstract}
Extriangulated categories provide a common framework for the study of exact categories and triangulated categories.
The homological structure of such a category is described by a biadditive bifunctor whose elements, called extensions, are realized by pairs of composable morphisms.
In this paper, we extend Balmer's separable descent theorem to this more general setting.
Since extriangulated categories need not have a suspension functor, the methods developed for triangulated categories cannot be directly applied.
To overcome these difficulties, 
we generalize the notions of stable monads and stable separability by requiring compatibility with extensions.
We first establish a separable descent theorem for pre-extriangulated categories and then prove that the analogues of the octahedral axiom also descend.
This yields a separable descent theorem for extriangulated categories.
As an application, we consider an extriangulated category with an admissible action of a finite group of invertible order. 
We establish the compatibility between equivariant structures and extensions,
and then prove that its equivariant category admits a canonical extriangulated structure without assuming that the original category is idempotent-complete.
\newline
\end{abstract} \maketitle

\tableofcontents


\section{Introduction}

Extriangulated categories were introduced by Nakaoka and Palu as a common generalization of exact categories and triangulated categories. 
An extriangulated category is an additive category $\mathcal{C}$ equipped with a biadditive bifunctor $\mathbb{E}\colon\mathcal{C}^{\mathrm{op}}\times\mathcal{C}\to Ab$ and an additive realization $\mathfrak{s}$ of $\mathbb{E}$ satisfying certain axioms ($\mathbf{Definition~\ref{def2.12}}$). 
By dropping the axioms (ET4) and $(\mathrm{ET4})^{\mathrm{op}}$, one obtains a pre-extriangulated category. 
The relationship between these two notions is analogous to that between triangulated and pre-triangulated categories. 
There are many extriangulated categories that are neither exact nor triangulated.
For example, the extension-closed subcategory $\operatorname{add}(k\oplus k[1])$ of $\mathrm{D}^{b}(\mathrm{mod}\,k)$, where $k$ is a field, is neither exact nor triangulated with respect to its induced extriangulated structure: the inflation $k\to 0$ is not a monomorphism, and $k[1]$ is a nonzero injective object.

Balmer’s separable descent theorem provides a pre-triangulation whose distinguished triangles are detected by the right adjoint \cite[Theorem~4.1]{Bal}. 
Sun applied this theorem to establish canonical pre-triangulations on equivariant categories \cite[Proposition~3.3]{Sun}. 
Using differential graded enhancements, Elagin constructed triangulated structures on equivariant categories \cite[Corollary~6.10]{Ela}. 
He and Le further showed that the canonical pre-triangulation satisfies the octahedral axiom under an admissible action of a finite group of invertible order \cite[Proposition~6.10]{HL}. 
In the context of extriangulated categories, Wu studied equivariant Higgs categories and established an equivalence of Frobenius extriangulated categories \cite[Theorem~5.9]{Wu}. 
Motivated by these results, we develop a general separable descent theory for extriangulated categories and apply it to the study of equivariant categories.

In Section~3, we develop a separable descent theory for extriangulated categories.
Unlike the triangulated case, the extension bifunctor of an extriangulated category need not be represented by a suspension functor.
To overcome this difficulty, we formulate appropriate notions of stable monads and stable separability in terms of extension bifunctors.
In particular, stable separability provides compatible retractions on both morphism groups and extension groups.

Let $(\mathcal{C},\mathbb{E}_{\mathcal{C}},\mathfrak{s}_{\mathcal{C}})$ be a pre-extriangulated category and let $\mathcal{D}$ be an idempotent-complete additive category equipped with a biadditive bifunctor $\mathbb{E}_{\mathcal{D}}$.
Consider an extension-compatible adjunction $F\dashv G$ with an exact stable monad $GF$ and a stably separable right adjoint $G$.
We construct an additive realization $\mathfrak{s}_{\mathcal{D}}$ characterized by
\[
\mathfrak{s}_{\mathcal{D}}(\delta)
=[A\overset{x}{\longrightarrow}B\overset{y}{\longrightarrow}C]
\quad\Longleftrightarrow\quad
\mathfrak{s}_{\mathcal{C}}(\Phi^G(\delta))
=[G(A)\overset{G(x)}{\longrightarrow}G(B)\overset{G(y)}{\longrightarrow}G(C)].
\]
The main steps are to establish the descent of short Yoneda exactness and to construct realizations by lifting and splitting compatible idempotents.
This allows us to verify the axioms (ET2), (ET3) and $(\mathrm{ET3})^{\mathrm{op}}$, and hence establish a separable descent theorem for pre-extriangulated categories ($\mathbf{Theorem~\ref{thm1}}$).
With respect to this structure, both $F$ and $G$ become exact.

A more substantial difficulty is to establish the descent of the axioms (ET4) and $(\mathrm{ET4})^{\mathrm{op}}$.
Although separability allows us to obtain commutative diagrams in $\mathcal{D}$ from those in $\mathcal{C}$, it does not directly ensure that the resulting sequences are $\mathbb{E}_{\mathcal{D}}$-triangles.
Rather than verifying these axioms directly, we use their equivalent characterization due to Kong, Lin and Wang \cite{KLW}.
We first show that a morphism is an inflation (resp. a deflation) if and only if its image under the right adjoint is an inflation (resp. a deflation). 
It follows that inflations and deflations are closed under composition.
We then combine contravariant short Yoneda exactness with stable separability to prove the descent of good completions.
These results establish (ET4) and $(\mathrm{ET4})^{\mathrm{op}}$ without imposing further conditions on the adjunction.
Consequently, we obtain a separable descent theorem for extriangulated categories ($\mathbf{Theorem~\ref{thm2}}$).
This theorem goes beyond the construction of a pre-extriangulated structure and provides a general method for transferring full extriangulated structures along adjunctions.

In Section~4, we apply the separable descent theorem to the equivariantization of extriangulated categories.
Let $(\mathcal{C},\mathbb{E},\mathfrak{s})$ be an extriangulated category with an admissible action of a finite group $G$ whose order is invertible in $\mathcal{C}$.
Unlike the additive case, it is not sufficient to consider the action of $G$ on morphism groups.
One also needs to construct a compatible action on extension groups and establish an additive realization of the invariant extensions.
For equivariant objects $(A,\alpha)$ and $(C,\gamma)$, we define a $G$-action on $\mathbb{E}(C,A)$ by
\[
\rho_g(\delta)= \mathbb{E}(\gamma_g,A) \circ \mathbb{E}(F_g(C),\alpha_g^{-1}) \circ \Phi^{g}_{C,A}(\delta)
\]
This gives rise to a biadditive bifunctor
\[
\mathbb{E}^G\colon
(\mathcal{C}^G)^{\mathrm{op}}\times\mathcal{C}^G
\longrightarrow Ab,
\]
where
\[
\mathbb{E}^G((C,\gamma),(A,\alpha))
=\mathbb{E}(C,A)^G.
\]

To apply the separable descent theorem, we study the adjunction
\[
\mathrm{Ind}\colon\mathcal{C}
\rightleftarrows\mathcal{C}^G\colon\omega,
\]
where $\mathrm{Ind}$ is the induction functor and $\omega$ is the forgetful functor.
We prove that this adjunction is compatible with extensions and that the induced stable monad
\[
\omega\mathrm{Ind}
=\oplus_{g\in G}F_g
\]
is exact.
A key step is to establish the stable separability of the forgetful functor.
For this purpose, in addition to the usual averaging map on morphism groups, we construct a retraction on extension groups given by
\[
\Gamma_{(C,\gamma),(A,\alpha)}(\delta)
=\frac{1}{|G|}\sum_{g\in G}\rho_g(\delta).
\]
We prove that these two retractions are compatible with each other.
Consequently, the separable descent theorem yields an extriangulated structure on $\mathcal{C}^G$ when $\mathcal{C}$ is idempotent-complete.

A further difficulty is to remove the assumption of idempotent completeness.
To overcome this difficulty, we extend the admissible action of $G$ to the idempotent completion $\widehat{\mathcal{C}}$ of $\mathcal{C}$.
We then prove that the induced fully faithful functor
\[
\iota_{\mathcal{C}}^G\colon
\mathcal{C}^G\longrightarrow\widehat{\mathcal{C}}^G
\]
has an extension-closed essential image.
This allows us to obtain an extriangulated structure on $\mathcal{C}^G$ from that on $\widehat{\mathcal{C}}^G$.
The resulting realization $\mathfrak{s}^G$ is characterized by
\[
\mathfrak{s}^G(\delta)=[(A,\alpha)\overset{x}{\longrightarrow}(B,\beta)\overset{y}{\longrightarrow}(C,\gamma)]
\quad\Longleftrightarrow\quad
\mathfrak{s}(\delta)=[A\overset{x}{\longrightarrow}B\overset{y}{\longrightarrow}C].
\]
Moreover, both the induction functor and the forgetful functor are exact.

Our result shows that equivariantization preserves extriangulated structures under admissible actions of finite groups of invertible order, without assuming idempotent completeness.
It provides a unified approach to equivariantization in exact and triangulated categories and also applies to extriangulated categories that are neither exact nor triangulated.

This paper is organized as follows: Section~2 recalls the preliminaries on extriangulated categories, idempotent completions, monads, group actions and separable functors. 
Section~3 proves the descent theorems for extriangulated categories. Section~4 constructs the extriangulated structure on the equivariant category.

\medskip

\noindent \textbf{Notation and conventions.}
Throughout this paper, we denote by $Ab$ the category of abelian groups.
For objects $X,Y$ in a category $\mathcal{C}$, we write $\mathcal{C}(X,Y)$ for the set of morphisms from $X$ to $Y$.
We write $gf$ or $g\circ f$ for the composition of two composable morphisms $f$ and $g$.
For a finite group $G$, we write $|G|$ for its order.
We denote by $\mathrm{Ind}$ and $\omega$ the induction functor and the forgetful functor, respectively.
An integer $n$ is said to be invertible in an additive category $\mathcal{C}$ if, for every pair of objects $X,Y\in\mathcal{C}$, multiplication by $n$ is an automorphism of the abelian group $\mathcal{C}(X,Y)$.
In this case, for any morphism $f\in\mathcal{C}(X,Y)$, we denote by $\frac{1}{n}f$ the unique morphism $g\in\mathcal{C}(X,Y)$ satisfying $ng=f$.
If $n$ is invertible in $\mathcal{C}$ and $\mathbb{E}\colon\mathcal{C}^{\mathrm{op}}\times\mathcal{C} \to Ab$ is a biadditive bifunctor, then multiplication by $n$ is also invertible on $\mathbb{E}(C,A)$ for all objects $A,C\in\mathcal{C}$.

\section{Preliminaries}

We recall the definitions and results on extriangulated categories, idempotent completions, monads, group actions and separable functors that we use below.

\subsection{Extriangulated categories}

Let us recall the definition and basic properties of extriangulated categories from \cite{NP}. Throughout this subsection, let $\mathcal{C}$ be an additive category, and $\mathit{Ab}$ denotes the category of abelian groups.

\begin{definition} 
Suppose $\mathcal{C}$ is equipped with a biadditive functor $\mathbb{E}:\mathcal{C}^{op}\times \mathcal{C} \to \mathit{Ab}$. For any pair of objects $\mathit{A},\mathit{C}\in\mathcal{C}$, an element $\delta \in \mathbb{E} \left ( \mathit{C} , \mathit{A}  \right ) $ is called an $\mathbb{E}$-\textit{extension}.
\end{definition}

\begin{remark} 
Let $\left ( \mathit{A} ,\delta ,\mathit{C}  \right ) $ be any $\mathbb{E}$-extension. Since $\mathbb{E}$ is a bifunctor, for any $\mathit{a} \in \mathcal{C} \left ( \mathit{A}  ,\mathit{A}'  \right )$ and $\mathit{c} \in \mathcal{C} \left ( \mathit{C}'  ,\mathit{C}  \right )$, we have $\mathbb{E}$-extensions
\[
\mathbb{E} \left ( \mathit{C} , \mathit{a}  \right )\left ( \delta  \right )  \in \mathbb{E} \left ( \mathit{C} , \mathit{A}'  \right ) \quad \textrm{and} \quad \mathbb{E} \left ( \mathit{c} , \mathit{A}  \right )\left ( \delta  \right )  \in \mathbb{E} \left ( \mathit{C}' , \mathit{A}  \right )  .
\]
We abbreviately denote them by $\mathit{a} _{*}\delta $ and $\mathit{c} ^{*}\delta $. 
In this terminology, we have
\[
\mathbb{E} \left ( \mathit{c} , \mathit{a}  \right )\left ( \delta  \right )=\mathit{c} ^{*}\mathit{a} _{*}\delta=\mathit{a} _{*}\mathit{c} ^{*}\delta 
\]
in $\mathbb{E} \left ( \mathit{C}' , \mathit{A}'  \right )$.
\end{remark}

\begin{definition} 
Let $\left ( \mathit{A} ,\delta ,\mathit{C}  \right )$, $\left ( \mathit{A}' ,\delta' ,\mathit{C}'  \right ) $ be any pair of $\mathbb{E}$-extension. A \textit{morphism} $\left ( \mathit{a},\mathit{c}   \right ) :\left ( \mathit{A} ,\delta ,\mathit{C}  \right )  \to \left ( \mathit{A}',\delta ',\mathit{C} '  \right ) $ of $\mathbb{E}$-extension is a pair of morphisms $\mathit{a} \in \mathcal{C} \left ( \mathit{A} ,\mathit{A} ' \right ) $ and $\mathit{c} \in \mathcal{C} \left ( \mathit{C} ,\mathit{C}'  \right ) $ in $\mathcal{C}$, satisfying the equality
\begin{center}
$\mathit{a} _{*} \delta =\mathit{c}^{*}  \delta' $.
\end{center}
Simply we denote it as $\left ( \mathit{a} ,\mathit{c}  \right ) :\delta \to \delta' $.\\
\indent We obtain the category $\mathbb{E} $-Ext$\left ( \mathcal{C}  \right ) $ of $\mathbb{E}$-extension, with composition and identities naturally induced from those in $\mathcal{C}$.
\end{definition}

\begin{remark} 
\textit{Let $\left ( \mathit{A} ,\delta ,C \right )$ be any $\mathbb{E}$-extension. We have the following.}
\begin{enumerate}
\item \textit{Any morphism $\mathit{a} \in \mathcal{C} \left (\mathit{A} ,\mathit{A}' \right ) $ gives rise to a morphism of $\mathbb{E}$-extension}
\begin{center}
$\left ( \mathit{a}  ,\mathrm{id_{\mathit{C} } } \right ) :\delta \to \mathit{a_{*}\delta  }$.
\end{center}
\item \textit{Any morphism $\mathit{c} \in \mathcal{C} \left (\mathit{C}' ,\mathit{C} \right ) $ gives rise to a morphism of $\mathbb{E}$-extension}
\begin{center}
$\left ( \mathrm{id_{\mathit{A} } },\mathit{c}  \right ) :\mathit{c^{*}}\delta \to \delta $.
\end{center} 
\end{enumerate}
\end{remark}
\begin{definition} For any $\mathit{A},\mathit{C}  \in \mathcal{C} $, the zero element $0\in \mathbb{E} \left ( \mathit{C} ,\mathit{A}  \right ) $ is called the \textit{split $\mathbb{E} $-extension}.
\end{definition}
\begin{definition} Let $\delta =\left ( \mathit{A},\delta ,\mathit{C}   \right ) $, $\delta' =\left ( \mathit{A}',\delta' ,\mathit{C}'   \right ) $ be any pair of $\mathbb{E}$-extension. Let 
\[
\begin{tikzcd}
    C \arrow[r,"l_{C}"] & C \oplus C'  & C' \arrow[l, "l_{C'}"']
\end{tikzcd}
\]
and
\[
\begin{tikzcd}
    A  & A \oplus A'\arrow[l,"p_{A}"'] \arrow[r, "p_{A'}"] & A' 
\end{tikzcd}
\]
be coproduct and product in $\mathcal{C} $, respectively. By the biadditivity of $\mathbb{E}$, we have a natural isomorphism
\begin{center}
$\mathbb{E} \left ( \mathit{C} \oplus \mathit{C'}  ,\mathit{A\oplus \mathit{A'} } \right )\cong \mathbb{E} \left ( \mathit{C} ,\mathit{A} \right )\oplus \mathbb{E} \left ( \mathit{C} ,\mathit{A'} \right )\oplus \mathbb{E} \left ( \mathit{C'},\mathit{A} \right )\oplus\mathbb{E} \left ( \mathit{C'},\mathit{A'} \right ) $.
\end{center}

\indent Let $\delta \oplus \delta' \in \mathbb{E} \left ( \mathit{C} \oplus \mathit{C'}  ,\mathit{A\oplus \mathit{A'} } \right ) $ be the element corresponding to $\left ( \delta ,0,0,\delta'  \right )  $ through this isomorphism. This is the unique element which satisfies
\begin{center}
$\mathbb{E} \left ( \mathit{l_{\mathit{C}},\mathit{p} _{\mathit{A} }   }  \right ) \left ( \delta \oplus \delta ' \right )=\delta $, $\mathbb{E}\left(\mathit{l_{\mathit{C}},\mathit{p} _{\mathit{A}' }   }  \right ) \left ( \delta \oplus \delta ' \right )=0 $
\end{center}
\begin{center}
$\mathbb{E} \left ( \mathit{l_{\mathit{C}'},\mathit{p} _{\mathit{A} }   }  \right ) \left ( \delta \oplus \delta ' \right )=0 $, $\mathbb{E}\left(\mathit{l_{\mathit{C}'},\mathit{p} _{\mathit{A}' }   }  \right ) \left ( \delta \oplus \delta ' \right )=\delta' $
\end{center}

\indent If $\mathit{A} =\mathit{A'}$ and $\mathit{C} =\mathit{C'} $, then the sum $\delta +\delta' \in \mathbb{E} \left ( \mathit{C} ,A \right ) $ of $\delta ,\delta' \in \mathbb{E} \left ( \mathit{C} ,\mathit{A}   \right ) $ is obtained by
\begin{center}
$\delta +\delta' =\mathbb{E} \left ( \Delta_{\mathit{C} }  ,\nabla_{\mathit{A} } \right ) \left ( \delta \oplus \delta'  \right ) $.
\end{center}
where $\Delta _{\mathit{C} }=
\begin{bmatrix}
 1\\
1
\end{bmatrix} :\mathit{C} \to \mathit{C} \oplus \mathit{C} $, $\nabla _{\mathit{A} } =\begin{bmatrix}
 1 &1
\end{bmatrix}:\mathit{A} \oplus \mathit{A} \to \mathit{A} 
$.
\end{definition}


\begin{definition} Let $\mathit{A} ,\mathit{C}\in \mathcal{C} $ be any pair of objects. Sequences of morphisms in $\mathcal{C}$
\begin{center}
$\mathit{A} \overset{\mathit{x} }{\longrightarrow} \mathit{B} \overset{\mathit{y} }{\longrightarrow}\mathit{C}$ and $\mathit{A} \overset{\mathit{x'} }{\longrightarrow} \mathit{B'} \overset{\mathit{y'} }{\longrightarrow}\mathit{C}$
\end{center}
are said to be \textit{equivalent} if there exists an isomorphism $\mathit{b}  \in \mathcal{C} \left ( \mathit{B} ,\mathit{B}'  \right ) $ which makes the following diagram commutative.
\begin{equation*}
\begin{tikzcd}[column sep=large, row sep=large]
A \arrow[r,"x"] \arrow[equal]{d} 
& B \arrow[r,"y"] \arrow[d,"b"] 
& C\arrow[equal]{d}\\
A \arrow[r,"x'"] 
& B' \arrow[r,"y'"] 
& C
\arrow[from=1-1, to=2-2, phantom, "\circlearrowright", pos=0.5] 
\arrow[from=1-2, to=2-3, phantom, "\circlearrowright", pos=0.5] 
\end{tikzcd}
\end{equation*}

\indent We denote the equivalence class of $\mathit{A} \overset{\mathit{x} }{\longrightarrow} \mathit{B} \overset{\mathit{y} }{\longrightarrow}\mathit{C}$ by $[ \mathit{A} \overset{\mathit{x} }{\longrightarrow} \mathit{B} \overset{\mathit{y} }{\longrightarrow}\mathit{C} ]$.
\end{definition}
\begin{definition}
\indent \begin{enumerate}
\item For any $\mathit{A} ,\mathit{C} \in \mathcal{C} $, we denote as
\begin{center} $0=[\mathit{A} \overset{\mathit{\begin{bmatrix}
1 \\
0
\end{bmatrix}} }{\longrightarrow} \mathit{A\oplus C} \overset{\mathit{\begin{bmatrix}
 0 & 1
\end{bmatrix}} }{\longrightarrow} \mathit{C}]$
\end{center}
\item For any $[\mathit{A} \overset{\mathit{x} }{\longrightarrow} \mathit{B} \overset{\mathit{y} }{\longrightarrow}\mathit{C}]$ and $[\mathit{A'} \overset{\mathit{x'} }{\longrightarrow} \mathit{B'} \overset{\mathit{y'} }{\longrightarrow}\mathit{C'}]$, we denote as 
\begin{center} \mbox{$[\mathit{A} \overset{\mathit{x} }{\longrightarrow} \mathit{B} \overset{\mathit{y} }{\longrightarrow}\mathit{C}]\oplus [\mathit{A'} \overset{\mathit{x'} }{\longrightarrow} \mathit{B'} \overset{\mathit{y'} }{\longrightarrow}\mathit{C'}]=[\mathit{A\oplus A'} \overset{\mathit{x\oplus x'} }{\longrightarrow} \mathit{B\oplus B'} \overset{\mathit{y\oplus y'} }{\longrightarrow}\mathit{C \oplus C'}]$.}
\end{center}
\end{enumerate}
\end{definition}
\begin{definition} 
Let $\mathfrak{s}$ be a correspondence which associates an equivalence class $\mathfrak{s}(\delta )=[\mathit{A} \overset{\mathit{x} }{\longrightarrow} \mathit{B} \overset{\mathit{y} }{\longrightarrow}\mathit{C}]$ to any $\mathbb{E}$-extension $\delta \in \mathbb{E} (\mathit{C} ,\mathit{A} )$. This $\mathfrak{s} $ is called a \textit{realization} of $\mathbb{E}$, if it satisfies the following condition $(*)$. In this case, we say that sequence $\mathit{A} \overset{\mathit{x} }{\longrightarrow} \mathit{B} \overset{\mathit{y} }{\longrightarrow}\mathit{C}$ realizes $\delta$, whenever it satisfies $\mathfrak{s} (\delta )=[\mathit{A} \overset{\mathit{x} }{\longrightarrow} \mathit{B} \overset{\mathit{y} }{\longrightarrow}\mathit{C}]$.

\begin{enumerate} 
\item[$(*)$] Let $\delta \in \mathbb{E} (\mathit{C},\mathit{A}  )$ and $\delta' \in \mathbb{E} (\mathit{C'},\mathit{A'})$ be any pair of $\mathbb{E}$-extension, with $\mathfrak{s}(\delta )=[\mathit{A} \overset{\mathit{x} }{\longrightarrow} \mathit{B} \overset{\mathit{y} }{\longrightarrow}\mathit{C}]$, $\mathfrak{s}(\delta' )=[\mathit{A'} \overset{\mathit{x'} }{\longrightarrow} \mathit{B'} \overset{\mathit{y'} }{\longrightarrow}\mathit{C'}]$. Then, for any morphism $(\mathit{a} ,\mathit{c} )\in \mathbb{E}$-Ext$(\mathcal{C} ) (\delta ,\delta' )$, there exists $\mathit{b} \in \mathcal{C} (\mathit{B} ,\mathit{B'} )$ which makes the following diagram commutative.
\end{enumerate}

\begin{equation}
\begin{tikzcd}[column sep=large, row sep=large]
A \arrow[r,"x"] \arrow[d,"a"] 
& B \arrow[r,"y"] \arrow[d,"b"] 
& C\arrow[d,"c"]\\
A' \arrow[r,"x'"] 
& B' \arrow[r,"y'"] 
& C'
\arrow[from=1-1, to=2-2, phantom, "\circlearrowright", pos=0.5] 
\arrow[from=1-2, to=2-3, phantom, "\circlearrowright", pos=0.5] 
\end{tikzcd}
\end{equation}
Remark that this condition does not depend on the choices of the representatives of the equivalence classes. In the above situation, we say that $(2.1)$ (or the triplet $(a,b,c)$) \textit{realizes} $(a,c)$.
\end{definition}
\begin{definition} Let $\mathcal{C}$, $\mathbb{E}$ be as above. A realization of $\mathbb{E}$ is said to be \textit{additive}, if it satisfies the following conditions.
\begin{enumerate}
\item[(i)] For any $\mathit{A} ,\mathit{C} \in \mathcal{C} $, the split $\mathbb{E}$-extension $0\in \mathbb{E} (\mathit{C} ,\mathit{A} )$ satisfies
\begin{center} $\mathfrak{s}(0) =0$
\end{center}
\item[(ii)] For any pair of $\mathbb{E}$-extension $\delta =(\mathit{A} ,\delta ,\mathit{C} )$ and $\delta' =(\mathit{A'} ,\delta' ,\mathit{C'} )$,
\begin{center} $\mathfrak{s}(\delta \oplus \delta' ) =\mathfrak{s} (\delta )\oplus \mathfrak{s} (\delta' )$
\end{center}
holds.
\end{enumerate}
\end{definition}
\begin{remark} \textit{If $\mathfrak{s} $ is an additive realization of $\mathbb{E}$, then the following holds.}
\begin{enumerate}
\item \textit{For any $\mathit{A} ,\mathit{C\in } \mathcal{C} $, if $0\in \mathbb{E} (\mathit{C} ,\mathit{A} )$ is realized by $\mathit{A} \overset{x}{\longrightarrow} \mathit{B\overset{y}{\longrightarrow} } \mathit{C} $, then there exist a retraction $\mathit{r} \in \mathcal{C} (\mathit{B},\mathit{A}  )$ of $x$ and a section $s\in \mathcal{C} (C,B)$ of $y$ which give an isomorphism $\begin{bmatrix}
r \\
y
\end{bmatrix}:B\overset{\cong }{\longrightarrow} A\oplus C$.} 
\item \textit{For any $\mathit{f} \in \mathcal{C} (\mathit{A} ,B)$, the sequence}
\begin{center} $\mathit{A} \overset{\begin{bmatrix}
1 \\
-f
\end{bmatrix}}{\longrightarrow} \mathit{A} \oplus \mathit{B} \overset{\begin{bmatrix}
  f&1
\end{bmatrix}}{\longrightarrow} \mathit{B} $
\end{center}
\textit{realizes the split $\mathbb{E}$-extension $0\in \mathbb{E} (\mathit{B} ,\mathit{A} )$.}
\end{enumerate}
\end{remark}


\begin{definition}\label{def2.12}
We call the pair $(\mathbb{E},\mathfrak{s}  )$ \textit{an external triangulation} of $\mathcal{C} $ if it satisfies the following conditions. In this case, we call $\mathfrak{s} $ an \textit{$\mathbb{E}$-triangulation} of $\mathcal{C} $, and call the triplet $(\mathcal{C} ,\mathbb{E},\mathfrak{s}  )$ an \textit{externally triangulated category}, or for short, \textit{extriangulated category}.
\begin{enumerate}
\item[$(\mathrm{ET1})$] $\mathbb{E} :\mathcal{C} ^{\mathrm{op} } \times \mathcal{C} \to \mathit{Ab} $ is a biadditive functor.
\item[$(\mathrm{ET2})$] $\mathfrak{s} $ is an additive realization of $\mathbb{E}$.
\item[$(\mathrm{ET3})$] Let $\delta \in \mathbb{E} (\mathit{C} ,\mathit{A} )$ and $\delta' \in \mathbb{E} (\mathit{C'} ,\mathit{A'} )$ be any pair of $\mathbb{E}$-extensions, realized as
\begin{center} $\mathfrak{s} (\delta )=[\mathit{A}\overset{x}{\longrightarrow} \mathit{B} \overset{y}{\longrightarrow}  \mathit{C} ]$, \quad $\mathfrak{s} (\delta' )=[\mathit{A'}\overset{x'}{\longrightarrow} \mathit{B'} \overset{y'}{\longrightarrow}  \mathit{C'} ]$
\end{center}
\indent For any commutative square
\begin{equation*}
\begin{tikzcd}[column sep=large, row sep=large]
A \arrow[r,"x"] \arrow[d,"a"] 
& B \arrow[r,"y"] \arrow[d,"b"] 
& C\\
A' \arrow[r,"x'"] 
& B' \arrow[r,"y'"] 
& C'
\arrow[from=1-1, to=2-2, phantom, "\circlearrowright", pos=0.5] 
\end{tikzcd}
\end{equation*}
in $\mathcal{C}$, there exists a morphism $(\mathit{a},\mathit{c}  ):\delta \to \delta' $ which is realized by $(\mathit{a} ,\mathit{b} ,\mathit{c} )$.
\item [$(\mathrm{ET3}) ^{\mathrm{op} } $]  Let $\delta \in \mathbb{E} (\mathit{C} ,\mathit{A} )$ and $\delta' \in \mathbb{E} (\mathit{C'} ,\mathit{A'} )$ be any pair of $\mathbb{E}$-extensions, realized as
\begin{center} $\mathfrak{s} (\delta )=[\mathit{A}\overset{x}{\longrightarrow} \mathit{B} \overset{y}{\longrightarrow}  \mathit{C} ]$, \quad $\mathfrak{s} (\delta' )=[\mathit{A'}\overset{x'}{\longrightarrow} \mathit{B'} \overset{y'}{\longrightarrow}  \mathit{C'} ]$
\end{center}
\indent For any commutative square
\begin{equation*}
\begin{tikzcd}[column sep=large, row sep=large]
A \arrow[r,"x"] 
& B \arrow[r,"y"] \arrow[d,"b"] 
& C\arrow[d,"c"]\\
A' \arrow[r,"x'"] 
& B' \arrow[r,"y'"] 
& C'
\arrow[from=1-2, to=2-3, phantom, "\circlearrowright", pos=0.5] 
\end{tikzcd}
\end{equation*}
in $\mathcal{C}$, there exists a morphism $(\mathit{a},\mathit{c}  ):\delta \to \delta' $ which is realized by $(\mathit{a} ,\mathit{b} ,\mathit{c} )$. 
\item[$(\mathrm{ET4})$] Let $(\mathit{A},\delta ,\mathit{D}  )$ and $(\mathit{B},\delta' ,\mathit{F}  )$ be $\mathbb{E}$-extensions realized by
\begin{center} $\mathit{A} \overset{f}{\longrightarrow} \mathit{B} \overset{f'}{\longrightarrow} \mathit{D}$ and $\mathit{B} \overset{g}{\longrightarrow} \mathit{C} \overset{g'}{\longrightarrow} \mathit{F} $
\end{center}
respectively. Then there exist an object $\mathit{E} \in \mathcal{C} $, a commutative diagram
\begin{center}
\begin{equation*}
\begin{tikzcd}[column sep=large, row sep=large]
A \arrow[r, "f"]       
  \arrow[d, equal]      
& B \arrow[r, "f'"]     
  \arrow[d, "g"']       
& D \arrow[d, "d"']     
\\
A \arrow[r, "h"']       
& C \arrow[r, "h'"']    
  \arrow[d, "g'"']      
& E \arrow[d, "e"']     
\\
& F \arrow[r, equal]    
& F
\arrow[from=1-1, to=2-2, phantom, "\circlearrowright", pos=0.5] 
\arrow[from=1-2, to=2-3, phantom, "\circlearrowright", pos=0.5] 
\arrow[from=2-2, to=3-3, phantom, "\circlearrowright", pos=0.5] 
\end{tikzcd}
\end{equation*}
\end{center}
in $\mathcal{C}$, and an $\mathbb{E}$-extension $\delta''  \in \mathbb{E} (\mathit{E} ,\mathit{A} )$ realized by $\mathit{A} \overset{h}{\longrightarrow} \mathit{C} \overset{h' }{\longrightarrow} \mathit{E} $, which satisfy the following compatibilities.
\begin{enumerate}
\item [(i)] $\mathit{D} \overset{d}{\longrightarrow} \mathit{E} \overset{e}{\longrightarrow} \mathit{F} $ realizes $\mathbb{E} (\mathit{F} ,\mathit{f'} )(\delta' )$,
\item [(ii)] $\mathbb{E} (\mathit{d},\mathit{A}  )({\delta }'' )=\delta $,
\item [(iii)] $\mathbb{E} (\mathit{E},\mathit{f}  )({\delta }'' )=\mathbb{E} (\mathit{e},\mathit{B}  )({\delta }' ) $.
\end{enumerate}
By (iii), $(\mathit{f} ,\mathit{e} ):\delta''  \longrightarrow \delta ' $ is a morphism of $\mathbb{E}$-extensions, realized by
\begin{center} $(\mathit{f},\mathrm{id}_{\mathit{C} }  ,\mathit{e}  ):[\mathit{A} \overset{h}{\longrightarrow}\mathit{C\overset{h' }{\longrightarrow} }\mathit{E}   ]\longrightarrow [\mathit{B\overset{g}{\longrightarrow} } \mathit{C} \overset{g' }{\longrightarrow} \mathit{F} ]$.
\end{center}
\item [$(\mathrm{ET4}) ^{\mathrm{op} } $] Let $(\mathit{D},\delta ,\mathit{B}  )$ and $(\mathit{F},\delta' ,\mathit{C}  )$ be $\mathbb{E}$-extensions realized by
\begin{center} 
$\mathit{D} \overset{f'}{\longrightarrow} \mathit{A} \overset{f}{\longrightarrow} \mathit{B}$ and $\mathit{F} \overset{g'}{\longrightarrow} \mathit{B} \overset{g}{\longrightarrow} \mathit{C} $
\end{center}
respectively. Then there exist an object $\mathit{E} \in \mathcal{C} $, a commutative diagram
\begin{equation*}
\begin{tikzcd}[column sep=large, row sep=large]
D \arrow[r,"d"] \arrow[equal]{d} 
& E \arrow[r,"e"] \arrow[d,"h'"] 
& F\arrow[d,"g'"]\\
D \arrow[r,"f'"] 
& A \arrow[r,"f"] \arrow[d,"h"] 
& B  \arrow[d,"g"]\\
&  C \arrow[equal]{r} 
&  C
\arrow[from=1-1, to=2-2, phantom, "\circlearrowright", pos=0.5] 
\arrow[from=1-2, to=2-3, phantom, "\circlearrowright", pos=0.5] 
\arrow[from=2-2, to=3-3, phantom, "\circlearrowright", pos=0.5] 
\end{tikzcd}
\end{equation*}
in $\mathcal{C}$, and an $\mathbb{E}$-extension $\delta''  \in \mathbb{E} (\mathit{C} ,\mathit{E} )$ realized by $\mathit{E} \overset{h'}{\longrightarrow} \mathit{A} \overset{h}{\longrightarrow} \mathit{C} $, which satisfy the following compatibilities.
\begin{enumerate}
\item [(i)] $\mathit{D} \overset{d}{\longrightarrow} \mathit{E} \overset{e}{\longrightarrow} \mathit{F} $ realizes $\mathbb{E} (\mathit{g'} ,\mathit{D} )(\delta)$,
\item [(ii)] $\mathbb{E} (\mathit{C},\mathit{e}  )({\delta }'' )=\delta' $,
\item [(iii)] $\mathbb{E} (\mathit{B},\mathit{d}  )({\delta })=\mathbb{E} (\mathit{g},\mathit{E}  )({\delta }'' ) $.
\end{enumerate}
By (iii), $(\mathit{d} ,\mathit{g} ):\delta  \longrightarrow \delta '' $ is a morphism of $\mathbb{E}$-extensions, realized by
\begin{center} $(\mathit{d},\mathrm{id}_{\mathit{A} }  ,\mathit{g}  ):[\mathit{D} \overset{f' }{\longrightarrow}\mathit{A}\overset{f}{\longrightarrow} \mathit{B}   ] \longrightarrow [\mathit{E\overset{h' }{\longrightarrow} } \mathit{A} \overset{h}{\longrightarrow} \mathit{C} ]$.
\end{center}
\end{enumerate}
\end{definition}

\begin{definition}
We call the triplet $(\mathcal{C},\mathbb{E},\mathfrak{s})$ a pre-extriangulated category if it satisfies $\mathrm{(ET1)}$, $\mathrm{(ET2)}$, $\mathrm{(ET3)}$ and $\mathrm{(ET3)}^{\mathrm{op}}$.
\end{definition}

\begin{definition}
Let $(\mathcal{C},\mathbb{E},\mathfrak{s})$ be a triplet satisfying (ET1) and (ET2).
\begin{enumerate}
\item A sequence $A\overset{x}{\longrightarrow}B\overset{y}{\longrightarrow}C$ is called a \textit{conflation} if it realizes some $\mathbb{E}$-extension $\delta\in\mathbb{E}(C,A)$.
\item A morphism $f\in\mathcal{C}(A,B)$ is called an \textit{inflation} if it admits some conflation $A\overset{f}{\longrightarrow}B\longrightarrow C$.
\item A morphism $f\in\mathcal{C}(A,B)$ is called a \textit{deflation} if it admits some conflation $K\longrightarrow A\overset{f}{\longrightarrow}B$.
\item If a conflation $A\overset{x}{\longrightarrow}B\overset{y}{\longrightarrow}C$ realizes an $\mathbb{E}$-extension $\delta\in\mathbb{E}(C,A)$, we call the pair
$(A\overset{x}{\longrightarrow}B\overset{y}{\longrightarrow}C,\delta)$
an $\mathbb{E}$-triangle and denote it by
\[
\begin{tikzcd}
A \arrow[r,"x"] & B \arrow[r,"y"] & C \arrow[r,dashed,"\delta"] & ~
\end{tikzcd}.
\]
\end{enumerate}
\end{definition}

\begin{definition}
Let $(\mathcal{C},\mathbb{E})$ be a pair satisfying $\mathrm{(ET1)}$. 
By Yoneda's lemma, any $\mathbb{E}$-extension $\delta\in\mathbb{E}(C,A)$ induces natural transformations
\[
\delta_{\sharp}\colon \mathcal{C}(-,C)\Rightarrow \mathbb{E}(-,A)
\quad\text{and}\quad
\delta^{\sharp}\colon \mathcal{C}(A,-)\Rightarrow \mathbb{E}(C,-).
\]
For any $X\in\mathcal{C}$, these $(\delta_{\sharp})_X$ and $\delta^{\sharp}_X$ are given as follows.
\begin{enumerate}
\item $(\delta_{\sharp})_X\colon \mathcal{C}(X,C)\to \mathbb{E}(X,A);\ f\mapsto f^{*}\delta$.
\item $\delta^{\sharp}_X\colon \mathcal{C}(A,X)\to \mathbb{E}(C,X);\ g\mapsto g_{*}\delta$.
\end{enumerate}
\end{definition}

\begin{definition}
Let $(\mathcal{C},\mathbb{E})$ be a pair satisfying $\mathrm{(ET1)}$.
A sequence
\[
\begin{tikzcd}
A \arrow[r,"x"] & B \arrow[r,"y"] & C \arrow[r,dashed,"\delta"] & ~
\end{tikzcd}
\]
with $\delta\in\mathbb{E}(C,A)$ is called \textit{contravariantly short Yoneda exact} if the following sequence of natural transformations is exact:
\[
\mathcal{C}(-,A)\overset{\mathcal{C}(-,x)}{\Longrightarrow}
\mathcal{C}(-,B)\overset{\mathcal{C}(-,y)}{\Longrightarrow}
\mathcal{C}(-,C)\overset{\delta_\sharp}{\Longrightarrow}
\mathbb{E}(-,A)\overset{\mathbb{E}(-,x)}{\Longrightarrow}
\mathbb{E}(-,B).
\]
Dually, we define \textit{covariantly short Yoneda exact} sequences.
A sequence is called \textit{short Yoneda exact} if it is both contravariantly and covariantly short Yoneda exact.
\end{definition}

\begin{lemma}\cite[Proposition~3.3]{NP}
Each $\mathbb{E}$-triangle in a pre-extriangulated category is short Yoneda exact.
\end{lemma}

\begin{lemma}\cite[Corollary~3.6]{NP}
Let $(\mathcal{C},\mathbb{E},\mathfrak{s})$ be a pre-extriangulated category.
Let $(a,b,c)$ be a morphism of $\mathbb{E}$-triangles.
If any two of $a$, $b$ and $c$ are isomorphisms, then so is the third.
\end{lemma}

\begin{lemma}\cite[Lemma~2.11]{WWZZ}\label{lem:direct-summands}
Let $(\mathcal{C},\mathbb{E},\mathfrak{s})$ be a pre-extriangulated category.
For $i=1,2$, let
\[
\Delta_i:\quad
\begin{tikzcd}
A_i \arrow[r,"x_i"] & B_i \arrow[r,"y_i"] & C_i \arrow[r,dashed,"\delta_i"] & ~
\end{tikzcd},
\]
where $\delta_i\in\mathbb{E}(C_i,A_i)$.
Then $\Delta_1\oplus\Delta_2$ is an $\mathbb{E}$-triangle if and only if both $\Delta_1$ and $\Delta_2$ are $\mathbb{E}$-triangles.
\end{lemma}

\begin{lemma}\cite[Corollary~3.16]{NP}
Let $(\mathcal{C},\mathbb{E},\mathfrak{s})$ be an extriangulated category.
If $x:A\longrightarrow B$ is an inflation and $f:A\longrightarrow D$ is any morphism, then
\[
\binom{f}{x}:A\longrightarrow D\oplus B
\]
is an inflation.
The dual statement holds for deflations.
\end{lemma}

\begin{definition}\cite{BTS2}
Let $(\mathcal{C},\mathbb{E},\mathfrak{s})$ and $(\mathcal{D},\mathbb{F},\mathfrak{t})$ be two extriangulated (resp.~pre-extriangulated) categories. An \textit{exact functor}, from $\mathcal{C}$ to $\mathcal{D}$ is the data of an additive covariant functor $F\colon \mathcal{C}\to \mathcal{D}$ and of a natural transformation
\[ 
\Phi \colon \mathbb{E}(-,-)\Longrightarrow  \mathbb{F}(F(-),F(-))
\]
such that, for any $\mathbb{E}$-triangle
\[
\begin{tikzcd}
A \arrow[r, "x"] & B \arrow[r, "y"] & C \arrow[r, dashed, "\delta"] & ~
\end{tikzcd}
\]
in $\mathcal{C}$, the diagram 
\[
\begin{tikzcd}
F(A) \arrow[r, "F(x)"] & F(B) \arrow[r, "F(y)"] & F(C) \arrow[r, dashed, "\Phi(\delta )"] & ~
\end{tikzcd}
\]
is an $\mathbb{F}$-triangle in $\mathcal{D}$. 
We denote the exact functor by $(F,\Phi)$.
\end{definition}




\begin{lemma}\cite[Remark 2.18]{NP}
Let $(\mathcal{C},\mathbb{E},\mathfrak{s})$ be an extriangulated (resp. pre-extriangulated) category, and let $\mathcal{D}\subseteq\mathcal{C}$ be an extension-closed full additive subcategory. If we define $\mathbb{E}_{\mathcal{D}}$ to be the restriction of $\mathbb{E}$ onto $\mathcal{D}^\mathrm{op}\times\mathcal{D}$, and define $\mathfrak{s}_{\mathcal{D}}$ by restricting $\mathfrak{s}$, then $(\mathcal{D},\mathbb{E}_{\mathcal{D}},\mathfrak{s}_{\mathcal{D}})$ becomes an extriangulated (resp. pre-extriangulated) category.
\end{lemma}

\begin{lemma}
Let $\mathcal{C}$ be an additive category and $\mathbb{E}:\mathcal{C}^{\mathrm{op}}\times\mathcal{C}\longrightarrow  Ab$ be a biadditive bifunctor.
If an integer $n$ is invertible in $\mathcal{C}$, then multiplication by $n$ is an automorphism of $\mathbb{E}(C,A)$ for all $A,C\in\mathcal{C}$.
\end{lemma}

\begin{proof}
Since $n$ is invertible in $\mathcal{C}$, the morphism $n \cdot \mathrm{id}_A$ is an isomorphism.
By the additivity of $\mathbb{E}(C,-)$, we have
\[
\mathbb{E}(C,n \cdot \mathrm{id}_A)=n \cdot \mathrm{id}_{\mathbb{E}(C,A)}.
\]
Since $\mathbb{E}(C,-)$ preserves isomorphisms, multiplication by $n$ on $\mathbb{E}(C,A)$ is an automorphism.
\end{proof}

\subsection{Idempotent completions}

We recall some basic facts about the splitting of idempotents and the extriangulated structure on the idempotent completion of an extriangulated category.

\begin{definition}
Let $\mathcal{C}$ be an additive category.
An idempotent $e:A\longrightarrow A$ is said to split if there exist an object $B\in\mathcal{C}$ and morphisms $i:B\longrightarrow A$ and $p:A\longrightarrow B$ such that $i \circ p=e$ and $p \circ i=\mathrm{id}_B$.
The category $\mathcal{C}$ is called \textit{idempotent-complete} if every idempotent splits.
\end{definition}

\begin{lemma}\label{lem:idempotent-splitting}
Let $\mathcal{C}$ be an idempotent-complete additive category and let $e:A\longrightarrow A$ be an idempotent.
Then both $e$ and $\mathrm{id}_A-e$ admit cokernels, and the canonical morphism
\[
\binom{\operatorname{coker}(e)}
{\operatorname{coker}(\mathrm{id}_A-e)}:
A\longrightarrow
\operatorname{Coker}(e)\oplus\operatorname{Coker}(\mathrm{id}_A-e)
\]
is an isomorphism.
\end{lemma}

\begin{proof}
The assertion follows from the direct sum decomposition of $A$ induced by the splittings of $e$ and $\mathrm{id}_A-e$.
\end{proof}

\begin{definition}
The \textit{idempotent completion} $\widehat{\mathcal{C}}$ of an additive category $\mathcal{C}$ is the category whose objects are pairs $(A,p)$, where $A\in\mathcal{C}$ and $p\in\mathcal{C}(A,A)$ satisfies $p^2=p$.
For any two objects $(A,p),(B,q)\in\widehat{\mathcal{C}}$, we let
\[
\widehat{\mathcal{C}}((A,p),(B,q))
=\{f\in\mathcal{C}(A,B)\mid q\circ f\circ p=f\}.
\]
The composition of morphisms is inherited from $\mathcal{C}$, and the identity morphism of $(A,p)$ is $p$.
\end{definition}

The category $\widehat{\mathcal{C}}$ is an idempotent-complete additive category.
Moreover, there is a fully faithful additive functor
\[
\iota_{\mathcal{C}}:\mathcal{C}\longrightarrow\widehat{\mathcal{C}},
\]
given by $\iota_{\mathcal{C}}(A)=(A,\mathrm{id}_A)$ and $\iota_{\mathcal{C}}(f)=f$.

\begin{definition}\cite{Msa,MsaC}
Let $(\mathcal{C},\mathbb{E},\mathfrak{s})$ be an extriangulated category and let $\widehat{\mathcal{C}}$ be its idempotent completion.
For any objects $(A,p),(C,q)\in\widehat{\mathcal{C}}$, we define
\[
\widehat{\mathbb{E}}((C,q),(A,p))=\operatorname{Im}(\mathbb{E}(q,p)).
\]
For any morphisms $a:(A,p)\longrightarrow(A',p')$ and $c:(C',q')\longrightarrow(C,q)$ in $\widehat{\mathcal{C}}$, we define
\[
\widehat{\mathbb{E}}(c,a)(\delta)=\mathbb{E}(c,a)(\delta)
\]
for any $\delta\in\widehat{\mathbb{E}}((C,q),(A,p))$.
Let $\delta\in\widehat{\mathbb{E}}((C,q),(A,p))$ with $\mathfrak{s}(\delta)=[A\overset{x}{\longrightarrow}B\overset{y}{\longrightarrow}C]$.
Choose an idempotent $r:B\longrightarrow B$ such that $r\circ x=x\circ p$ and $y\circ r=q\circ y$.
We define
\[
\widehat{\mathfrak{s}}(\delta)
=[(A,p)\overset{x\circ p}{\longrightarrow}(B,r)\overset{q\circ y}{\longrightarrow}(C,q)].
\]
\end{definition}

\subsection{Monads}

We recall the notion of a monad, which will be used in the construction of stable monads in Section~3.

\begin{definition}\cite[Definition~2.1]{Bal}
Let $\mathcal C$ be a category. A \textit{monad} on $\mathcal C$ is a triple $(M,\mu,\eta)$, often just written $M$, where $M\colon \mathcal C\to \mathcal C$ is an endofunctor, $\mu\colon M^2\to M$ (the \textit{multiplication}) and $\eta\colon \operatorname{Id}_{\mathcal C}\to M$ (the \textit{unit}) are natural transformations such that the following diagrams, expressing associativity and two-sided unit, commute.
\[
\begin{tikzcd}[column sep=large, row sep=large]
M^3 \arrow[r, "M\mu"] \arrow[d, "\mu M"']
& M^2 \arrow[d, "\mu"] \\
M^2 \arrow[r, "\mu"']
& M
\end{tikzcd}
\quad\text{and}\quad
\begin{tikzcd}[column sep=large, row sep=large]
M \arrow[r, "M\eta"] \arrow[dr, equal]
& M^2 \arrow[d, "\mu"]
& M \arrow[l, "\eta M"'] \arrow[dl, equal] \\
& M
\end{tikzcd}.
\]
\end{definition}

\subsection{Group actions and equivariant functors}

We recall basic facts on group actions and equivariant functors. The details are found in \cite{DGNO}; compare \cite{Del,Ela,RR}.
Let $G$ be an arbitrary group. We write $G$ multiplicatively and denote its unit by $e$. Let $\mathcal{C}$ be an arbitrary category.

\begin{definition}
A \textit{(left)} $G$-\textit{action} on $\mathcal{C}$ consists of the data $\{F_g,\varepsilon_{g,h}\mid g,h\in G\}$, where each $F_g\colon \mathcal{C}\rightarrow \mathcal{C}$ is an autoequivalence and each $\varepsilon_{g,h}\colon F_gF_h\rightarrow F_{gh}$ is a natural isomorphism such that the following $2$-cocycle condition holds
\begin{equation}\label{eq1}
\varepsilon_{gh,k}\circ \varepsilon_{g,h}F_k=\varepsilon_{g,hk}\circ F_g\varepsilon_{h,k}
\end{equation}
for all $g,h,k\in G$. This condition is equivalent to the following commutative diagram.
\[
\begin{tikzcd}[column sep=large, row sep=large]
F_gF_hF_k \arrow[r,"\varepsilon_{g,h}F_k"] \arrow[d,"F_g\varepsilon_{h,k}"']
& F_{gh}F_k \arrow[d,"\varepsilon_{gh,k}"] \\
F_gF_{hk} \arrow[r,"\varepsilon_{g,hk}"]
& F_{ghk}
\end{tikzcd}
\]
We observe that there exists a unique natural isomorphism $u\colon F_e\rightarrow \mathrm{Id}_{\mathcal{C}}$, called the \textit{unit} of the action, satisfying $\varepsilon_{e,e}=F_e u$; moreover, we have $F_e u=u F_e$ by $\mathrm{(\ref{eq1})}$.
\end{definition}

\begin{definition}
A \textit{$G$-equivariant} object in $\mathcal{C}$ is a pair $(A,\alpha)$, where $A$ is an object in $\mathcal{C}$
and $\alpha$ assigns, for each $g\in G$, an isomorphism $\alpha_g\colon A \rightarrow F_g(A)$ subject to the relations
\begin{equation*}
\alpha_{gh}=(\varepsilon_{g,h})_A\circ F_g(\alpha_h)\circ \alpha_g.
\end{equation*}
These relations imply that $\alpha_e=u_A^{-1}$. A morphism $f\colon (A,\alpha)\rightarrow(B,\beta)$
between two $G$-equivariant objects is a morphism $f\colon A\rightarrow B$ in $\mathcal{C}$ such
that $\beta_g \circ f = F_g(f)\circ \alpha_g$ for each $g\in G$.
We denote by $\mathcal{C}^G$ the category of $G$-equivariant objects.
\end{definition}

\begin{remark}
Associated to two given $G$-equivariant objects $(A,\alpha)$ and $(B,\beta)$, the $\mathrm{Hom}$ set $\mathrm{Hom}_{\mathcal{C}}(A,B)$ carries a (left) $G$-action by 
\[
g.f=\beta_g^{-1}\circ F_g(f)\circ \alpha_g
\]
for each $g\in G$ and $f\colon A\to B$.
Then by the very definition, we have the following identity
\begin{equation*}
\mathrm{Hom}_{\mathcal{C}^G}\bigl((A,\alpha),(B,\beta)\bigr)=\mathrm{Hom}_{\mathcal{C}}(A,B)^G.
\end{equation*}
Here, for any set $S$ with a $G$-action, we denote by $S^G$ the subset of fixed elements.
\end{remark}

\begin{definition}
Let $G$ be a finite group acting on an additive category $\mathcal{C}$, and let $\mathcal{C}^G$ denote the category of $G$-equivariant objects. We denote by
\[
\omega:\mathcal C^G\longrightarrow\mathcal C
\]
the forgetful functor, which forgets the $G$-equivariant structure. More precisely, for an equivariant object $(A,\alpha)$ and an equivariant morphism $f:(A,\alpha)\rightarrow(B,\beta)$,
we set
\[
\omega(A,\alpha)=A
\quad\text{and}\quad
\omega(f)=f.
\]
We denote by
\[
\mathrm{Ind}:\mathcal{C}\longrightarrow\mathcal{C}^G
\]
the induction functor, which equips objects with equivariant structures. More precisely, for an object $A$ and a morphism $f:A \rightarrow B $,
we let
\[
\mathrm{Ind}(A)=(\oplus _{g\in G}F_g(A),\lambda^A)
\quad\text{and}\quad
\mathrm{Ind}(f)=\oplus _{g\in G}F_g(f).
\]
The equivariant structure $\lambda^A=\{\lambda_h^A\}_{h\in G} $ is given by
\[
\lambda^A_h:\oplus _{g\in G}F_g (A) \overset{\cong }{\longrightarrow} \oplus _{g\in G}F_{hg} (A)\overset{\oplus_{g\in G}\varepsilon_{h,g,A}^{-1} }{\longrightarrow} \oplus _{g\in G}F_{h}F_{g} (A)\overset{\cong }{\longrightarrow} F_{h}\oplus _{g\in G}F_{g} (A).
\]
\end{definition}

\subsection{Separable functors}
We recall separable functors and Rafael's theorem.

\begin{definition}\cite[Definition 3.7]{Bal}
Let $\mathcal{D}$ and $\mathcal{C}$ be additive categories. An additive functor $F\colon \mathcal{D}\to \mathcal{C}$ is \textit{separable} if there are group homomorphisms
\[
H_{A,B}\colon \mathcal{C}(F(A),F(B))\longrightarrow \mathcal{D}(A,B)
\]
such that
\[
H_{A,B}(F(f)) = f
\]
for each $f\colon A \rightarrow B$, and
\[
H_{A',B'}\big(F(v)\circ g\circ F(u)\big) = v\circ H_{A,B}(g)\circ u
\]
whenever $u\colon A'\rightarrow A$, $g \colon F(A)\rightarrow F(B)$, and $v\colon B\rightarrow B'$.
\end{definition}

\begin{remark}\cite[Theorem 1.2]{Raf}\label{rem2}
Suppose
\[
 F:\mathcal{C} \rightleftarrows \mathcal{D}:G, \quad F\dashv G,
\]
is an adjunction with unit $\eta$ and counit $\epsilon$. 
$G$ is separable if and only if the counit $\epsilon\colon FG \Rightarrow \mathrm{Id}_{\mathcal{D}}$ has a section
\[
\xi \colon \mathrm{Id}_{\mathcal{D}} \Longrightarrow FG,
\]
that is, a natural transformation $\xi$ such that $\epsilon\circ \xi = \mathrm{id}$.
The correspondence between $H$ and $\xi$ is given by the following formulas for $A,B\in \mathcal{D}$ and $f\colon G(A) \to G(B)$ in $\mathcal{C}$.
\[
\xi_A = H_{A,FG(A)}(\eta_{G(A)}\colon G(A)\longrightarrow GFG(A)) \quad \text{and} \quad H_{A,B}(f) = \epsilon_B \circ F(f) \circ \xi_A.
\]
\end{remark}

\begin{lemma}\cite[Lemma~2.14]{Sun}
Let $G$ be a finite group acting on an additive category $\mathcal{C}$.
\begin{enumerate}
\item[$(1)$] $\omega$ is a faithful conservative additive functor. $\mathrm{Ind}$ is left and right adjoint to $\omega$ such that the composition $(A,\alpha) \rightarrow \mathrm{Ind}\circ\omega(A,\alpha) \rightarrow (A,\alpha)$ of adjunctions equals $|G|\cdot\mathrm{Id}_{(A,\alpha)}$.
\item[$(2)$] $\mathrm{Ind}$ is a separable functor. If $|G|$ is invertible in $\mathcal{C}$, then $\omega: \mathcal{C}^G \rightarrow \mathcal{C}$ is a separable functor.
\item[$(3)$] If $\mathcal{C}$ is idempotent-complete and $|G|$ is invertible in $\mathcal{C}$ then each object $(A,\alpha) \in \mathcal{C}^G$ is a direct summand of $\mathrm{Ind}\circ\omega(A,\alpha)$ in $\mathcal{C}^G$.
\item[$(4)$] If $\mathcal{C}$ is idempotent-complete then so is $\mathcal{C}^G$.
\end{enumerate}
\end{lemma}

\begin{example}\label{ex1}
Let $G$ be a finite group whose order is invertible in $\mathcal{C}$.
For the forgetful functor $\omega $ and $(A,\alpha),(B,\beta) \in \mathcal{C}^G$, we can define 
\begin{align*}
H_{(A,\alpha),(B,\beta)}\colon \mathcal{C}(\omega(A,\alpha),\omega(B,\beta)) &\longrightarrow \mathcal{C}^G((A,\alpha),(B,\beta))\\
f &\longmapsto  \frac{1}{|G|} \sum _{g\in G} \beta _{g}^{-1}\circ  F_{g}(f) \circ \alpha _{g}.
\end{align*}
\end{example}

\section{Separable descent theorem for extriangulated categories}

In this section, motivated by Balmer's separable descent theorem for triangulated categories \cite{Bal}, we establish separable descent theorems for pre-extriangulated categories and extriangulated categories.
In contrast to the triangulated case, the biadditive functor of an extriangulated category is not necessarily represented by a suspension functor.
Therefore, it is necessary to take into account the compatibility of the functors, transformations and separability with extension.

\subsection{Stable monads and stable separability}

\begin{definition}
Let $(\mathcal{C},\mathbb{E}_{\mathcal{C}})$ and $(\mathcal{D},\mathbb{E}_{\mathcal{D}})$ satisfy $\mathrm{(ET1)}$.
An \textit{extension-compatible} functor is an additive functor $F:\mathcal{C} \rightarrow \mathcal{D}$ with a natural transformation
\[
\Phi_{-,-}^F: \mathbb{E}_{\mathcal{C}}(-,-) \longrightarrow \mathbb{E}_{\mathcal{D}}(F(-),F(-)).
\]
\end{definition}

If $F$ and $G$ are extension-compatible functors, then $GF$ is extension-compatible with the natural transformation $\Phi_{-,-}^{GF}=\Phi_{F(-),F(-)}^G \circ \Phi_{-,-}^F$.
When no confusion can arise, we abbreviately denote $\Phi_{-,-}^F$ by $\Phi^F$.

\begin{definition}
Let $(\mathcal{C},\mathbb{E})$ satisfy $\mathrm{(ET1)}$.
Let $(M, \mu ,\eta )$ be a monad on $\mathcal{C}$.
An additive monad is called stable if it satisfies the following conditions.
\begin{enumerate}
\item[$(1)$] The functor $M$ is extension-compatible. Thus, there is a natural transformation
\[
\Phi_{-,-}^M: \mathbb{E}(-,-) \longrightarrow \mathbb{E}(M(-),M(-));
\]
\item[$(2)$] For any $A,C \in \mathcal{C}$, the multiplication $\mu$ and unit $\eta$ satisfy
\begin{align*}
\mathbb{E}(M^2(C),\mu_A) \circ \Phi_{M(C),M(A)}^M\circ \Phi_{C,A}^M
&=\mathbb{E}(\mu_C,M(A)) \circ \Phi_{C,A}^M,\\
\mathbb{E}(C,\eta_A) 
&=\mathbb{E}(\eta_C, M(A)) \circ \Phi_{C,A}^M.
\end{align*}
\end{enumerate}
\end{definition}

\begin{remark}\label{rem1}
Given an adjunction $F : \mathcal{C} \rightleftarrows \mathcal{D} : G$, let $\eta : \operatorname{Id}_{\mathcal{C}} \Rightarrow GF$ be the unit and $\epsilon : FG \Rightarrow \operatorname{Id}_{\mathcal{D}}$ be the counit of this adjunction. Then $M := GF$ is a monad on $\mathcal{C}$, with unit $\eta$ and multiplication $\mu := G\epsilon F : M^2 = G(FG)F \overset{G\epsilon F}{\Rightarrow}  GF = M$. We say that $M$ is realized by the adjunction $(F,G)$.
If $(\mathcal{C},\mathbb{E}_{\mathcal{C}})$ and $(\mathcal{D},\mathbb{E}_{\mathcal{D}})$ also satisfy $\mathrm{(ET1)}$ and the functors $F$ and $G$ are extension-compatible, 
we tacitly assume that the adjunction respects the extensions. 
That is, 
\[
\mathbb{E}_{\mathcal{C}}(\eta_{C},GF(A)) \circ  \Phi ^{G}_{F(C),F(A)} \circ   \Phi^{F}_{C,A} =\mathbb{E}_{\mathcal{C}}(C,\eta_{A}),
\]
\[
\mathbb{E}_{\mathcal{D}}(FG(C),\epsilon_{A})  \circ \Phi^{F}_{G(C),G(A)}  \circ  \Phi ^{G}_{C,A}  =\mathbb{E}_{\mathcal{D}}(\epsilon_{C},A) .
\]
In that case, the monad $GF$ is stable.

\end{remark}


\begin{definition}
Let $(\mathcal{C},\mathbb{E}_{\mathcal{C}})$ and $(\mathcal{D},\mathbb{E}_{\mathcal{D}})$ be pairs satisfying $\mathrm{(ET1)}$.
An additive functor $G:\mathcal{D} \rightarrow \mathcal{C}$ is stably separable if it satisfies the following conditions.
\begin{enumerate}
\item[$(1)$] $G$ is extension-compatible. Thus, there is a natural transformation
\[
\Phi_{-,-}^G: \mathbb{E}_{\mathcal{D}}(-,-) \longrightarrow \mathbb{E}_{\mathcal{C}}(G(-),G(-));
\]
\item[$(2)$] $G$ is separable. Thus, there exist retractions
\[
H_{A,B}\colon \mathcal{C}(G(A),G(B))\longrightarrow \mathcal{D}(A,B)
\]
of the group homomorphisms induced by $G$ on morphisms
\item[$(3)$] $\Phi^G_{-,-}$ admits a retraction $\Gamma_{-,-} $ of the group homomorphisms induced by $G$ on extensions such that 
for any $a \in \mathcal{C}(G(A),G(A'))$ and any $c \in \mathcal{C}(G(C'),G(C))$, we have 
\[
\Gamma_{C,A'} \circ \mathbb{E}_{\mathcal{C}}(G(C),a) \circ \Phi_{C,A}^G=\mathbb{E}_{\mathcal{D}}(C,H_{A,A'}(a)),
\]
\[
\Gamma_{C',A} \circ \mathbb{E}_{\mathcal{C}}(c,G(A)) \circ \Phi_{C,A}^G=\mathbb{E}_{\mathcal{D}}(H_{C',C}(c),A).
\]
\end{enumerate}
\end{definition}

\begin{lemma}\label{lem1}
Let $(\mathcal{C},\mathbb{E}_{\mathcal{C}})$ and $(\mathcal{D},\mathbb{E}_{\mathcal{D}})$ be pairs satisfying $\mathrm{(ET1)}$.
Let $F:\mathcal{C} \rightleftarrows \mathcal{D}:G$ be an adjunction ($F$ left adjoint and $G$ right adjoint) of extension-compatible functors with unit $\eta$ and counit $\epsilon$.
Suppose that $G:\mathcal{D}\to \mathcal{C}$ is stably separable. 
Let $\xi$ be the section of $\epsilon$ corresponding to $H$ in $\mathbf{Remark~\ref{rem2}}$.
Then for all $A,C \in \mathcal{D}$, we have 
\[
\mathbb{E}_{\mathcal{D} }(\xi _{C},FG(A))\circ   \Phi^{F}_{G(C),G(A)}  \circ  \Phi ^{G}_{C,A}  =\mathbb{E}_{\mathcal{D} }(C,\xi  _{A}),
\]
\end{lemma}

\begin{proof}
Since $GF:\mathcal{C}\to \mathcal{C}$ is a stable monad, we have
\[
\mathbb{E}_{\mathcal{C}}(\eta_{G(C)},GFG(A)) \circ  \Phi ^{G}_{FG(C),FG(A)} \circ   \Phi^{F}_{G(C),G(A)}  \circ  \Phi ^{G}_{C,A}  =\mathbb{E}_{\mathcal{C}}(G(C),\eta_{G(A)})  \circ  \Phi ^{G}_{C,A}.
\]
As $G$ is stably separable, it follows that
\[
\mathbb{E}_{\mathcal{D}}(\xi_{C},FG(A)) \circ \Phi^{F}_{G(C),G(A)}  \circ  \Phi ^{G}_{C,A}  =\mathbb{E}_{\mathcal{D} }(C,\xi_{A}).
\]
\end{proof}

\subsection{Separable descent for pre-extriangulated categories}

Let $(\mathcal{C},\mathbb{E}_{\mathcal{C}},\mathfrak{s}_{\mathcal{C}})$ be a pre-extriangulated category. 
Let $(\mathcal{D},\mathbb{E}_{\mathcal{D}})$ be a pair satisfying $\mathrm{(ET1)}$.
Suppose that $G:\mathcal{D} \rightarrow \mathcal{C}$ is an $\mathrm{extension}$-$\mathrm{compatible}$ functor with a natural transformation $\Phi^{G}$.
Let $\mathfrak{s}_{\mathcal{D}}$ be a correspondence that associates a set of sequences
to each $\mathbb{E}_{\mathcal{D}}$-extension $\delta \in \mathbb{E}_{\mathcal{D}}(C,A)$. 
The sequences in $\mathfrak{s}_{\mathcal{D}}(\delta)$ are precisely those whose images under $G$ are conflations in $\mathfrak{s}_{\mathcal{C}}(\Phi^{G}(\delta))$.
More precisely, for a sequence $A\overset{x}{\longrightarrow}  B \overset{y}{\longrightarrow} C$ in $\mathcal{D}$,
the sequence $A\overset{x}{\longrightarrow}  B \overset{y}{\longrightarrow} C$ belongs to $\mathfrak{s}_{\mathcal{D}}(\delta)$ 
if and only if $\mathfrak{s}_{\mathcal{C}}(\Phi^{G}(\delta))=[G(A)\overset{G(x)}{\longrightarrow}  G(B) \overset{G(y)}{\longrightarrow} G(C)]$.

\begin{lemma}\label{lem2}
Let $(\mathcal{C},\mathbb{E}_{\mathcal{C}},\mathfrak{s}_{\mathcal{C}})$ be a pre-extriangulated category.
Let $(\mathcal{D},\mathbb{E}_{\mathcal{D}})$ be a pair satisfying $\mathrm{(ET1)}$.
Let $G$ be an extension-compatible and stably separable functor. 
If $\mathfrak{s}_{\mathcal{C}}(\Phi^{G}(\delta))=[G(A)\overset{G(x)}{\longrightarrow}  G(B) \overset{G(y)}{\longrightarrow} G(C)]$, 
then the sequence 
\[
\begin{tikzcd}
A \arrow[r,"x"] & B \arrow[r,"y"] & C \arrow[r, dashed, "\delta"] & ~
\end{tikzcd}
\]
is short Yoneda exact.
In other words, the following sequences of natural transformations 
\[
\mathcal{D}(-,A)\overset{\mathcal{D}(-,x)}{\Longrightarrow} \mathcal{D}(-,B)\overset{\mathcal{D}(-,y)}{\Longrightarrow}\mathcal{D}(-,C)
\overset{\delta_\sharp }{\Longrightarrow}\mathbb{E}_{\mathcal{D}}(-,A)\overset{\mathbb{E}_{\mathcal{D}}(-,x)}{\Longrightarrow}\mathbb{E}_{\mathcal{D}}(-,B)
\]
and
\[
\mathcal{D}(C,-) \overset{\mathcal{D}(y,-)}{\Longrightarrow}\mathcal{D}(B,-)\overset{\mathcal{D}(x,-)}{\Longrightarrow}\mathcal{D}(A,-)
\overset{\delta^\sharp }{\Longrightarrow}\mathbb{E}_{\mathcal{D}}(C,-)\overset{\mathbb{E}_{\mathcal{D}}(y,-)}{\Longrightarrow}\mathbb{E}_{\mathcal{D}}(B,-)
\]
are  exact.
\end{lemma}

\begin{proof}
We prove the exactness of the first sequence. The proof for the second is dual.
The exactness of the first sequence means that
\[
\mathcal{D}(X,A)\overset{\mathcal{D}(X,x)}{\longrightarrow} \mathcal{D}(X,B)\overset{\mathcal{D}(X,y)}{\longrightarrow}
\mathcal{D}(X,C)\overset{(\delta_\sharp)_{X} }{\longrightarrow}\mathbb{E}_{\mathcal{D}}(X,A)\overset{\mathbb{E}_{\mathcal{D}}(X,x)}{\longrightarrow}\mathbb{E}_{\mathcal{D}}(X,B)
\]
is exact in $\mathrm{Ab}$ for any $X \in\mathcal{D}$. 

Since 
$\begin{tikzcd}
G(A) \arrow[r,"G(x)"] & G(B) \arrow[r,"G(y)"] & G(C) \arrow[r, dashed, "\Phi^{G}(\delta)"] & ~
\end{tikzcd}$
is an $\mathbb{E}_{\mathcal{C}}$-triangle, the sequence
\[
\mathcal{C}(G(X),G(A))\overset{\mathcal{C}(G(X),G(x))}{\longrightarrow} \mathcal{C}(G(X),G(B))\overset{\mathcal{C}(G(X),G(y))}{\longrightarrow}
\mathcal{C}(G(X),G(C))
\]
\[
\overset{((\Phi^{G}(\delta))_\sharp)_{G(X)}}{\longrightarrow}\mathbb{E}_{\mathcal{C}}(G(X),G(A))
\overset{\mathbb{E}_{\mathcal{C}}(G(X),G(x))}{\longrightarrow}\mathbb{E}_{\mathcal{C}}(G(X),G(B))
\]
is exact in $Ab$ for any $X \in \mathcal{D}$.

\noindent \underline{Exactness at $\mathcal{D}(X,B)$}

Since $G(y)\circ G(x)=0$, we have $y\circ x=0$. Hence, $\mathcal{D}(X,y) \mathcal{D}(X,x)=0$.

Let $b\in\mathcal{D}(X,B)$ be a morphism satisfying $\mathcal{D}(X,y)(b)=y\circ b=0$.
Then $G(y) \circ G (b)=0$.
There is a morphism $a\in\mathcal{C}(G(X),G(A))$ satisfying $G(b) = G(x) \circ a = \mathcal{C}(G(X),G(x))(a)$.

Since $G$ is a separable functor,
there are group homomorphisms
\[
H_{X,B}\colon \mathcal{C}(G(X),G(B))\longrightarrow \mathcal{D}(X,B),
\]
\[
G(x) \circ a \longmapsto  x\circ H_{X,A}(a).
\]
Thus, $b=H_{X,B}(G(b))=H_{X,B}(G(x) \circ a)=x\circ H_{X,A}(a)$. 
The desired morphism is $H_{X,A}(a)$.

\noindent \underline{Exactness at $\mathcal{D}(X,C)$}

Since $((\Phi^{G}_{C,A}(\delta))_\sharp)_{G(B)} (G(y))= \mathbb{E}_{\mathcal{C} } (G(y),G(A))  \circ \Phi ^{G }_{C,A} (\delta )=\Phi ^{G }_{B,A} \circ \mathbb{E}_{\mathcal{D} }(y,A)(\delta)=0$, we have $(\delta _{\sharp })_B (y)=\mathbb{E}_{\mathcal{D} }(y,A)(\delta)=0$.
Hence, for any $b \in \mathcal{D}(X,B)$, we have $(\delta_\sharp)_{X}  \mathcal{D}(X,y)(b)=\mathbb{E}_{\mathcal{D} } (y \circ b,A)(\delta)=\mathbb{E}_{\mathcal{D} } (b,A) \circ \mathbb{E}_{\mathcal{D} } (y ,A)(\delta)=0$. 
That is, $(\delta_\sharp)_{X}  \mathcal{D}(X,y)=0$.

Let $c\in\mathcal{D}(X,C)$ be a morphism satisfying $(\delta _{\sharp })_{X} (c)=\mathbb{E}_{\mathcal{D} }(c,A)(\delta)=0$.
Then $((\Phi^{G}_{C,A}(\delta))_\sharp)_{G(X)} (G(c))=\mathbb{E}_{\mathcal{C} } (G(c),G(A))  \circ \Phi ^{G}_{C,A} (\delta )=0$.
There is a morphism $b\in\mathcal{C}(G(X),G(B))$ satisfying $G(c) = G(y) \circ b = \mathcal{C}(G(X),G(y))(b)$.
Since $G$ is a separable functor, 
it follows that $c=H_{X,C}(G(c))=H_{X,C}(G(y) \circ b)=y\circ H_{X,B}(b)$.
The desired morphism is $H_{X,B}(b)$.

\noindent \underline{Exactness at $\mathbb{E}_{\mathcal{D}}(X,A)$}

For each morphism $c \in \mathcal{D}(X,C)$, we have $\mathbb{E}_{\mathcal{C} }(G(X),G(x))  (((\Phi^{G}_{C,A}(\delta))_\sharp)_{G(X)}(G(c)))=\mathbb{E}_{\mathcal{C} }(G(c),G(B)) \circ \mathbb{E}_{\mathcal{C} }(G(C),G(x)) \circ \Phi^{G}_{C,A}(\delta )=\Phi^{G}_{X,B} \circ \mathbb{E}_{\mathcal{D} }(c,B) \circ \mathbb{E}_{\mathcal{D} }(C,x) (\delta )=0$. 
Hence, $\mathbb{E}_{\mathcal{D}}(X,x)  ((\delta_\sharp)_{X} (c))=\mathbb{E}_{\mathcal{D} }(c,B) \circ \mathbb{E}_{\mathcal{D} }(C,x) (\delta )=0$. 
That is, $\mathbb{E}_{\mathcal{D}}(X,x)  (\delta_\sharp)_{X} =0$.

Let $\theta \in \mathbb{E}_{\mathcal{D}}(X,A)$ be any $\mathbb{E}_{\mathcal{D}}$-extension satisfying $\mathbb{E}_{\mathcal{D}}(X,x) (\theta)=0$.
Then $\mathbb{E}_{\mathcal{C}}(G(X),G(x)) (\Phi ^{G}_{X,A} (\theta))=0$.
There is a morphism $c\in\mathcal{C}(G(X),G(C))$ satisfying $\Phi ^{G}_{X,A} (\theta)= ((\Phi^{G}_{C,A}(\delta))_\sharp)_{G(X)}(c)=\mathbb{E}_{\mathcal{C}}(c ,G(A)) \circ \Phi ^{G}_{C,A} (\delta )$.
Since $G$ is a stably separable functor,
the morphism $c\in\mathcal{C}(G(X),G(C))$ satisfies the following equalities.
\begin{align*}
& \theta \\
=& \Gamma_{X,A} \circ \Phi ^{G}_{X,A} (\theta)\\
=& \Gamma_{X,A}(((\Phi^{G}_{C,A}(\delta))_\sharp)_{G(X)}(c))\\
=& \Gamma_{X,A} \circ \mathbb{E}_{\mathcal{C}}(c,G(A)) \circ \Phi ^{G}_{C,A} (\delta )\\
=& \mathbb{E}_{\mathcal{D}}(H_{X,C}(c) ,A) \circ \Gamma_{C,A} \circ \Phi ^{G}_{C,A} (\delta )\\
=& \mathbb{E}_{\mathcal{D}}(H_{X,C}(c) ,A) (\delta ).
\end{align*}
The desired morphism is $H_{X,C}(c)$.
\end{proof}

\begin{proposition}\label{prop1}
Let $(\mathcal{C},\mathbb{E}_{\mathcal{C}},\mathfrak{s}_{\mathcal{C}})$ be a pre-extriangulated category.
Let $(\mathcal{D},\mathbb{E}_{\mathcal{D}})$ be a pair satisfying $\mathrm{(ET1)}$.
Let $G$ be an extension-compatible and stably separable functor.  
Then sequences in $\mathfrak{s}_{\mathcal{D}}(\delta)$  are equivalent, once it is nonempty.
\end{proposition}

\begin{proof}
Suppose that $\mathfrak{s}_{\mathcal{D}}(\delta)$ and $\mathfrak{s}_{\mathcal{D}}(\delta')$ are nonempty, where $\delta\in\mathbb{E}_{\mathcal{D}}(C,A)$ and $\delta'\in\mathbb{E}_{\mathcal{D}}(C',A')$.
Let 
$A\overset{x}{\longrightarrow} B\overset{y}{\longrightarrow} C$ be in $\mathfrak{s}_{\mathcal{D}}(\delta)$ and 
$A'\overset{x'}{\longrightarrow} B'\overset{y'}{\longrightarrow} C'$ be in $\mathfrak{s}_{\mathcal{D}}(\delta')$.
Then $\mathfrak{s}_{\mathcal{C}}(\Phi^{G}(\delta))=[G(A)\overset{G(x)}{\longrightarrow} G(B)\overset{G(y)}{\longrightarrow} G(C)]$ and
$\mathfrak{s}_{\mathcal{C}}(\Phi^{G}(\delta'))=[G(A')\overset{G(x')}{\longrightarrow} G(B')\overset{G(y')}{\longrightarrow} G(C')]$.
For any morphism $(\mathit{a} ,\mathit{c} )\in \mathbb{E}_{\mathcal{D}}$-Ext$(\mathcal{D} ) (\delta ,\delta' )$, 
we have $(G(\mathit{a}) ,G(\mathit{c}) )\in \mathbb{E}_{\mathcal{C}}$-Ext$(\mathcal{C}) (\Phi ^{G}(\delta) ,\Phi ^{G}(\delta' ))$ by the naturality of $\Phi^{G}$.
Thus, there exists $\mathit{r} \in \mathcal{C} (G(\mathit{B}) ,G(\mathit{B'}) )$ making the following diagram commutative.
Its rows are sequences in $\mathfrak{s}_{\mathcal{C}}(\Phi^{G}(\delta))$ and $\mathfrak{s}_{\mathcal{C}}(\Phi^{G}(\delta'))$.
\[
\begin{tikzcd}[column sep=large, row sep=large]
G(A) \arrow[r,"G(x)"] \arrow[d,"G(a)"] 
& G(B) \arrow[r,"G(y)"] \arrow[d,"r"] 
& G(C) \arrow[d,"G(c)"] \arrow[r, dashed,"\Phi ^{G}(\delta)"] &~\\
G(A') \arrow[r,"G(x')"] 
& G(B') \arrow[r,"G(y')"] 
& G(C') \arrow[r, dashed,"\Phi ^{G}(\delta')"] &~
\end{tikzcd}.
\]
Let $b = H_{B,B'}(r)$. It follows that the diagram 
\[
\begin{tikzcd}[column sep=large, row sep=large]
A \arrow[r,"x"] \arrow[d,"a"] 
& B \arrow[r,"y"] \arrow[d,"b"] 
& C \arrow[d,"c"] \\
A' \arrow[r,"x'"] 
& B' \arrow[r,"y'"] 
& C' 
\end{tikzcd}.
\]
is commutative.

Thus, if $A\overset{x}{\longrightarrow} B\overset{y}{\longrightarrow} C$ and $A\overset{x'}{\longrightarrow} B'\overset{y'}{\longrightarrow} C$ belong to $\mathfrak{s}_{\mathcal{D}}(\delta)$, we have the following commutative diagram.
\[
\begin{tikzcd}[column sep=large, row sep=large]
A \arrow[r,"x"] \arrow[d, equal] 
& B \arrow[r,"y"] \arrow[d,"b"] 
& C \arrow[d, equal]  \\
A \arrow[r,"x'"] 
& B' \arrow[r,"y'"] 
& C 
\end{tikzcd}.
\]
By $\mathbf{Lemma~\ref{lem2}}$, we obtain the following morphisms of exact sequences of abelian groups.

\[
\begin{tikzcd}[column sep=large, row sep=large]
\mathcal{D}(B',A) \arrow[r,"{\mathcal{D}(B',x)}"] \arrow[d,"{\mathcal{D}(B',\mathrm{id}_{A} )}"'] 
& \mathcal{D}(B',B) \arrow[r,"{\mathcal{D}(B',y)}"] \arrow[d,"{\mathcal{D}(B',b)}"] 
& \mathcal{D}(B',C) \arrow[r,"(\delta _{\sharp }) _{B'}"] \arrow[d,"{\mathcal{D}(B',\mathrm{id}_{C} )}"] 
& \mathbb{E}_{\mathcal{D}}(B',A)  \arrow[d,"{\mathbb{E}_{\mathcal{D}}(B',\mathrm{id}_{A} )}"] \\
\mathcal{D}(B',A) \arrow[r,"{\mathcal{D}(B',x')}"]
&\mathcal{D}(B',B') \arrow[r,"{\mathcal{D}(B',y')}"] 
& \mathcal{D}(B',C) \arrow[r,"(\delta _{\sharp }) _{B'} "]
& \mathbb{E}_{\mathcal{D}}(B',A) 
\end{tikzcd}.
\]
and
\[
\begin{tikzcd}[column sep=large, row sep=large]
\mathcal{D}(C,B) \arrow[r,"{\mathcal{D}(y',B)}"] \arrow[d,"{\mathcal{D}(\mathrm{id}_{C},B)}"'] 
& \mathcal{D}(B',B) \arrow[r,"{\mathcal{D}(x',B)}"] \arrow[d,"{\mathcal{D}(b,B)}"] 
& \mathcal{D}(A,B) \arrow[r,"\delta ^{\sharp } _{B}"] \arrow[d,"{\mathcal{D}(\mathrm{id}_{A} ,B)}"] 
& \mathbb{E}_{\mathcal{D}}(C,B)  \arrow[d,"{\mathbb{E}_{\mathcal{D}}(\mathrm{id}_{C},B)}"] \\
\mathcal{D}(C,B) \arrow[r,"{\mathcal{D}(y,B)}"]
&\mathcal{D}(B,B) \arrow[r,"{\mathcal{D}(x,B)}"] 
& \mathcal{D}(A,B) \arrow[r,"\delta ^{\sharp } _{B}"]
& \mathbb{E}_{\mathcal{D}}(C,B) 
\end{tikzcd}.
\]
The first diagram shows the surjectivity of $\mathcal{D}(B',b)$. Thus $b$ has a right inverse in $\mathcal{D}$.
Dually, the second diagram shows the surjectivity of $\mathcal{D}(b,B)$, and thus $b$ also has a left inverse.
That is, $b$  is an isomorphism.
\end{proof}

\begin{lemma}\label{lem3}
Let $(\mathcal{C},\mathbb{E})$ satisfy $\mathrm{(ET1)}$.
Suppose that 
$\begin{tikzcd}
A \arrow[r, "x"] & B \arrow[r, "y"] & C \arrow[ r,dashed, "\delta"] & ~
\end{tikzcd}$
is short Yoneda-exact.
Consider the following commutative diagram in $\mathcal{C}$.
\[
\begin{tikzcd}[column sep=large, row sep=large]
A \arrow[r, "x"] \arrow[d, "p"']& B \arrow[r, "y"] \arrow[d, "q"]& C \arrow[ d, "r"] \arrow[ r,dashed, "\delta"] & ~\\
A \arrow[r, "x"]  & B \arrow[r, "y"] & C \arrow[ r,dashed, "\delta"] & ~
\end{tikzcd}.
\]
That is, $q \circ x=x \circ p$, $r \circ y=y \circ q$ and $\mathbb{E}(C,p)(\delta)=\mathbb{E}(r,A)(\delta)$.
If any two of three are idempotents, then the remaining one can be replaced by an idempotent making the diagram commutative.
\end{lemma}

\begin{proof}
Suppose that $p$ and $q$ are idempotents. 
$r^2$ also makes the diagram commute.
Let $h=r^2-r$.
From $\mathbb{E}(h,A) (\delta)=\mathbb{E}(r^2-r,A) (\delta)=\mathbb{E}(C,p^2-p) (\delta)=0$, we have $h=y \circ \overline{h}$. 
Then $h^2=h \circ y \circ \overline{h}=0$, since $h \circ y=(r^2-r) \circ y=0$. 
Applying the trick of lifting idempotents, we set 
\[
e=r+h-2r \circ h.
\]
Since $e=r+h-2r \circ h=3r^2-2r^3$, we have that $e$ makes the diagram commute. 
From $h^2=0$, we have $e^2=r^2+2r \circ h-4r^2 \circ h$ and then replacing $r^2$ by $r+h$, we have $e^2=r+h-2r \circ h=e$.

Suppose that $q$ and $r$ are idempotents. 
$p^2$ also makes the diagram commute.
Let $h=p^2-p$.
From $\mathbb{E}(C,h) (\delta)=\mathbb{E}(C,p^2-p) (\delta)=\mathbb{E}(r^2-r,A) (\delta)=0$, we have $h=\overline{h} \circ x$. 
Then $h^2=\overline{h} \circ x \circ h=0$, since $x \circ h=x \circ (p^2-p)=0$. 
Applying the trick of lifting idempotents, we set 
\[
e=p+h-2p \circ h.
\]
Since $e=p+h-2p \circ h=3p^2-2p^3$, we have that $e$ makes the diagram commute. 
From $h^2=0$, we have $e^2=p^2+2p \circ h-4p^2 \circ h$ and then replacing $p^2$ by $p+h$, we have $e^2=p+h-2p \circ h=e$.

Suppose that $p$ and $r$ are idempotents. Since $y$ is a pseudo-cokernel of $x$, we have the assertion by \cite[Lemma 3.4(1)]{Sun}.
\end{proof}


\begin{proposition}\label{prop2}
Let $(\mathcal{C},\mathbb{E}_{\mathcal{C}},\mathfrak{s}_{\mathcal{C}})$ be a pre-extriangulated category.
Let $(\mathcal{D},\mathbb{E}_{\mathcal{D}})$ be a pair satisfying $\mathrm{(ET1)}$.
Suppose that $\mathcal{D}$ is idempotent-complete.
Let $F:\mathcal{C} \rightleftarrows \mathcal{D}:G$ be an adjunction ($F$ left adjoint and $G$ right adjoint) of extension-compatible functors.
Suppose that the stable monad $GF:\mathcal{C}\to \mathcal{C}$ is exact and that $G:\mathcal{D}\to \mathcal{C}$ is a stably separable functor. 
Then $\mathfrak{s}_{\mathcal{D}}$ is an additive \textit{realization} of $\mathbb{E}_{\mathcal{D}}$
i.e. $(\mathcal{D},\mathbb{E}_{\mathcal{D}},\mathfrak{s}_{\mathcal{D}})$ satisfies $\mathrm{(ET2)}$.
\end{proposition}

\begin{proof}
We show that $\mathfrak{s}_{\mathcal{D}}$ is nonempty for each $\mathbb{E}_{\mathcal{D}}$-extension. 
For $\delta \in \mathbb{E}_{\mathcal{D}}(C,A)$, we have a conflation 
$G(A)\overset{x}{\longrightarrow} B\overset{y}{\longrightarrow} G(C)$ that realizes $\Phi ^{G}(\delta) \in \mathbb{E}_{\mathcal{C}}(G(C),G(A))$. 
That is, $\mathfrak{s}_{\mathcal{C}}(\Phi ^{G}(\delta))=[G(A)\overset{x}{\longrightarrow} B\overset{y}{\longrightarrow} G(C)]$.
Let $\eta\colon \mathrm{Id} \Rightarrow GF$ (resp. $\epsilon\colon FG \Rightarrow \mathrm{Id}$) be the unit (resp. counit) of the adjunction $(F,G)$. 
Since $GF$ is exact, we have $\mathfrak{s}_{\mathcal{C}}(\Phi ^{G} \circ \Phi ^{F} \circ \Phi ^{G}(\delta))=[GFG(A)\overset{GF(x)}{\longrightarrow} GF(B)\overset{GF(y)}{\longrightarrow} GFG(C)]$.
Thus, $FG(A)\overset{F(x)}{\longrightarrow} F(B)\overset{F(y)}{\longrightarrow} FG(C)$ belongs to $\mathfrak{s}_{\mathcal{D}}(\Phi ^{F} \circ \Phi ^{G}(\delta))$.
Since $G:\mathcal{D}\to \mathcal{C}$ is a stably separable functor, $\epsilon$ has a section $\xi$ by $\mathbf{Remark~\ref{rem2}}$.
We obtain the following commutative diagram with rows being sequences in $\mathfrak{s}_{\mathcal{D}}(\Phi ^{F} \circ \Phi ^{G}(\delta))$ by $\mathbf{Lemma~\ref{lem1}}$ and $\mathbf{Remark~\ref{rem1}}$.
\[
\begin{tikzcd}[column sep=large, row sep=large]
FG(A) \arrow[r, "F(x)"] \arrow[d, "e_1"'] 
&F(B) \arrow[r, "F(y)"] \arrow[d, "e_2"]
&FG(C)  \arrow[r, dashed,"\mathrm{\Phi^{F}} \circ \Phi ^{G}(\delta)"]  \arrow[d, "e_3"] &~\\
FG(A) \arrow[r, "F(x)"]  
&F(B) \arrow[r, "F(y)"] 
&FG(C)  \arrow[r, dashed,"\mathrm{\Phi^{F}} \circ \Phi ^{G}(\delta)"]   &~
\end{tikzcd},
\]
Here $e_1=1-\xi_{A} \epsilon_{A}$, $e_3=1-\xi_{C} \epsilon_{C}$.
The existence of $e_2$ follows from the proof of $\mathbf{Proposition~\ref{prop1}}$. 
Then we can take $e_2$ to be an idempotent by $\mathbf{Lemma~\ref{lem3}}$. 
Moreover, $\epsilon_A=\operatorname{coker}(e_1)$ and $\epsilon_C=\operatorname{coker}(e_3)$. The morphism $f_2=\operatorname{coker}(e_2)$ exists since $\mathcal{D}$ is idempotent-complete. 
Then there is a morphism of sequences
\[
\begin{tikzcd}[column sep=large, row sep=large]
\Delta \arrow[d, "\partial_1 "]
&FG(A) \arrow[r, "F(x)"] \arrow[d, "\epsilon_A"']
&F(B) \arrow[r, "F(y)"] \arrow[d, "f_2"]
&FG(C) \arrow[d, "\epsilon_C"] \arrow[r, dashed,"\mathrm{\Phi^{F}} \circ \Phi ^{G}(\delta)"] &~\\
\Delta_1 & A \arrow[r, "b"] & X \arrow[r, "c"] & C \arrow[r, dashed,"\delta "] & ~
\end{tikzcd},
\]
where $b$ and $c$ are the unique morphisms that make the above diagram commute. 
Furthermore, the commutative diagram
\[
\begin{tikzcd}[column sep=large, row sep=large]
FG(A) \arrow[r, "F(x)"] \arrow[d, "1-e_1"']
&F(B) \arrow[r, "F(y)"] \arrow[d, "1-e_2"]
&FG(C) \arrow[d, "1-e_3"] \arrow[r, dashed,"\mathrm{\Phi^{F}} \circ \Phi ^{G}(\delta)"] &~\\
FG(A) \arrow[r, "F(x)"] 
&F(B) \arrow[r, "F(y)"] 
&FG(C) \arrow[r, dashed,"\mathrm{\Phi^{F}} \circ \Phi ^{G}(\delta)"] &~
\end{tikzcd},
\]
yields a morphism of sequences
\[
\begin{tikzcd}[column sep=large, row sep=large]
\Delta \arrow[d, "\partial_2"]
&FG(A) \arrow[r, "F(x)"] \arrow[d, "f'_1"']
&F(B)  \arrow[r, "F(y)"] \arrow[d, "f'_2"]
&FG(C) \arrow[d, "f'_3"] \arrow[r, dashed,"\mathrm{\Phi^{F}} \circ \Phi ^{G}(\delta)"] & ~\\
\Delta_2 & A' \arrow[r, "b'"] & X' \arrow[r, "c'"] & C'\arrow[r, dashed,"\delta' "] & ~
\end{tikzcd}.
\]
Here $f'_i=\mathrm{coker}(1-e_i)$. There are morphisms $s_i'$ such that $s_i' \circ f_i'=e_i$ and $f_i' \circ s_i'=\mathrm{id}$.
Hence,
\begin{align*}
 &\mathbb{E}_{\mathcal{D}}(FG(C), f_1') \circ \mathrm{\Phi^{F}} \circ \Phi ^{G}(\delta)\\
=&\mathbb{E}_{\mathcal{D}}(FG(C), f_1' \circ s_1' \circ f_1') \circ \mathrm{\Phi^{F}} \circ \Phi ^{G}(\delta)\\
=&\mathbb{E}_{\mathcal{D}}(s_3' \circ f_3', A') \circ \mathbb{E}_{\mathcal{D}}(FG(C), f_1') \circ \mathrm{\Phi^{F}} \circ \Phi ^{G}(\delta)\\
=&\mathbb{E}_{\mathcal{D}}(f_3', A') \circ \mathbb{E}_{\mathcal{D}}(s_3', A') \circ \mathbb{E}_{\mathcal{D}}(FG(C), f_1') \circ \mathrm{\Phi^{F}} \circ \Phi ^{G}(\delta).
\end{align*}
Let $\delta'=\mathbb{E}_{\mathcal{D}}(s_3', A') \circ \mathbb{E}_{\mathcal{D}}(FG(C), f_1') \circ \mathrm{\Phi^{F}} \circ \Phi ^{G}(\delta)$.
Then $b'$, $c'$ and $\delta'$ are the unique morphisms and extension that make the above diagram commute and $\mathbb{E}_{\mathcal{D}}(FG(C), f'_1) \circ \mathrm{\Phi^{F}} \circ \Phi ^{G}(\delta)=\mathbb{E}_{\mathcal{D}}(f'_3, A') (\delta ')$. 
We obtain the isomorphism of sequences
\[
\binom{\partial _1}{\partial _2}:\Delta \longrightarrow \Delta_1 \oplus \Delta _2.
\]
Since $G(\Delta)$ is an $\mathbb{E}_{\mathcal{C}}$-triangle for $\Phi ^{G} \circ \Phi ^{F} \circ \Phi ^{G}(\delta)$, $G(\Delta_1)$ is an $\mathbb{E}_{\mathcal{C}}$-triangle for $\Phi ^{G} (\delta)$ by \cite[Lemma~2.11]{WWZZ}. 
Hence, $\Delta_1$ is in $\mathfrak{s}_{\mathcal{D}}(\delta)$. 
This proves that $\mathfrak{s}_{\mathcal{D}}$ is nonempty for each $\mathbb{E}_{\mathcal{D}}$-extension.
It follows from $\mathbf{Proposition~\ref{prop1}}$ and the proof of $\mathbf{Proposition~\ref{prop1}}$ that $\mathfrak{s}_{\mathcal{D}}$ is a realization of $\mathbb{E}_{\mathcal{D}}$.
Moreover, the additivity of $\mathfrak{s}_{\mathcal{D}}$ follows from that of $\mathfrak{s}_{\mathcal{C}}$.
\end{proof}

\begin{proposition}\label{prop3}
Let $(\mathcal{C},\mathbb{E}_{\mathcal{C}},\mathfrak{s}_{\mathcal{C}})$ be a pre-extriangulated category.
Let $(\mathcal{D},\mathbb{E}_{\mathcal{D}})$ be a pair satisfying $\mathrm{(ET1)}$.
Suppose that $\mathcal{D}$ is idempotent-complete.
Let $F:\mathcal{C} \rightleftarrows \mathcal{D}:G$ be an adjunction ($F$ left adjoint and $G$ right adjoint) of extension-compatible functors.
Suppose that the stable monad $GF:\mathcal{C}\to \mathcal{C}$ is exact and that $G:\mathcal{D}\to \mathcal{C}$ is a stably separable functor. 
Then $(\mathcal{D}, \mathbb{E}_{\mathcal{D}}, \mathfrak{s}_{\mathcal{D}})$ satisfies $\mathrm{(ET3)}$ and $\mathrm{(ET3)}^{\mathrm{op}}$.
\end{proposition}

\begin{proof}
Let $\delta \in \mathbb{E}_{\mathcal{D}}(C,A)$ and $\delta' \in \mathbb{E}_{\mathcal{D}}(C',A')$ be $\mathbb{E}_{\mathcal{D}}$-extensions with realizations
\[
\mathfrak{s}_{\mathcal{D}} (\delta )=[\mathit{A}\overset{x}{\longrightarrow} \mathit{B} \overset{y}{\longrightarrow}  \mathit{C} ] \quad \text{and} \quad
\mathfrak{s}_{\mathcal{D}} (\delta' )=[\mathit{A'}\overset{x'}{\longrightarrow} \mathit{B'} \overset{y'}{\longrightarrow}  \mathit{C'} ].
\]
Then $\Phi ^{G}(\delta ) \in \mathbb{E}_{\mathcal{C}}(G(C),G(A))$ and $\Phi ^{G}(\delta' ) \in \mathbb{E}_{\mathcal{C}}(G(C'),G(A'))$, realized as
\[
\mathfrak{s}_{\mathcal{C}} (\Phi^{G}(\delta ))=[G( \mathit{A})\overset{G (x)}{\longrightarrow} G (\mathit{B}) \overset{G (y)}{\longrightarrow}  G (\mathit{C}) ]
\]
and
\[
\mathfrak{s}_{\mathcal{C}} (\Phi^{G}(\delta'))=[G (\mathit{A'})\overset{G (x')}{\longrightarrow} G (\mathit{B'}) \overset{G (y')}{\longrightarrow}  G (\mathit{C'}) ].
\]
For any commutative square
\begin{equation*}
\begin{tikzcd}[column sep=large, row sep=large]
A \arrow[r,"x"] \arrow[d,"a"] 
& B \arrow[r,"y"] \arrow[d,"b"] 
& C \arrow[r,dashed,"\delta"] & ~\\
A' \arrow[r,"x'"] 
& B' \arrow[r,"y'"] 
& C' \arrow[r,dashed,"\delta'"] & ~
\arrow[from=1-1, to=2-2, phantom, "\circlearrowright", pos=0.5] 
\end{tikzcd}
\end{equation*}
in $\mathcal{D}$, we obtain the following commutative square.
\begin{equation*}
\begin{tikzcd}[column sep=large, row sep=large]
G (A) \arrow[r,"G (x)"] \arrow[d,"G (a)"] 
& G (B) \arrow[r,"G (y)"] \arrow[d,"G (b)"] 
& G (C)  \arrow[r,dashed,"\Phi^{G}(\delta)"] & ~\\
G (A') \arrow[r,"G (x')"] 
& G (B') \arrow[r,"G (y')"] 
& G (C') \arrow[r,dashed,"\Phi^{G}(\delta')"] & ~
\arrow[from=1-1, to=2-2, phantom, "\circlearrowright", pos=0.5] 
\end{tikzcd}
\end{equation*}
There is a morphism $(G(a), r):\Phi^{G}(\delta) \to \Phi^{G}(\delta') $ realized by $(G(a), G(b), r )$.
Define $c = H_{C,C'}(r)$. Then $(a,c)$ is realized by $(a,b,c)$.
This proves $\mathrm{(ET3)}$. The proof of $\mathrm{(ET3)}^\mathrm{op}$ is dual to that of $\mathrm{(ET3)}$.
\end{proof}

This gives the following pre-extriangulated version of Balmer's separable descent theorem.

\begin{theorem}\label{thm1}
Let $(\mathcal{C},\mathbb{E}_{\mathcal{C}},\mathfrak{s}_{\mathcal{C}})$ be a pre-extriangulated category.
Let $(\mathcal{D},\mathbb{E}_{\mathcal{D}})$ be a pair satisfying $\mathrm{(ET1)}$.
Suppose that $\mathcal{D}$ is idempotent-complete.
Let $F:\mathcal{C} \rightleftarrows \mathcal{D}:G$ be an adjunction ($F$ left adjoint and $G$ right adjoint) of extension-compatible functors.
Suppose that the stable monad $GF:\mathcal{C}\to \mathcal{C}$ is exact and that $G:\mathcal{D}\to \mathcal{C}$ is a stably separable functor. 
Then $(\mathcal{D},\mathbb{E}_{\mathcal{D}}, \mathfrak{s}_{\mathcal{D}})$ is a pre-extriangulated category.
The conflations in $\mathfrak{s}_{\mathcal{D}}(\delta)$ are precisely those whose images under $G$ are conflations in $\mathfrak{s}_{\mathcal{C}}(\Phi^{G}(\delta))$.
Moreover, with this pre-extriangulation both functors $F$ and $G$ become exact.
\end{theorem}

\begin{proof}
We have proved $\mathrm{(ET2)}$ in $\mathbf{Proposition~\ref{prop2}}$, and $\mathrm{(ET3)}$ together with $\mathrm{(ET3)}^{\mathrm{op}}$ in $\mathbf{Proposition~\ref{prop3}}$.
By the definition of $\mathfrak{s}_{\mathcal{D}}$ and the exactness of $GF$, it is obvious that $F$ and $G$ are exact.
\end{proof}

\subsection{Reflection of inflations and deflations}

\begin{lemma}\cite{KLW}\label{lem4}
Let $(\mathcal{C},\mathbb{E},\mathfrak{s})$ be a pre-extriangulated category. 
Consider the following conditions:

$\mathrm{(ET0)}$ Let $x: A \longrightarrow  B$ and $y: B \longrightarrow  C$ be morphisms in $\mathcal{C}$. If both $x$ and $y$ are inflations, then so is $y \circ x$.

$\mathrm{(ET0)^{op}}$ Let $x: A \longrightarrow  B$ and $y: B \longrightarrow  C$ be morphisms in $\mathcal{C}$. If both $x$ and $y$ are deflations, then so is $y \circ x$.

$\mathrm{(ET4}$-$\mathrm{2)}$ Let 
$\begin{tikzcd} 
A \arrow[r, "x"] & B \arrow[r, "y"] & C \arrow[r, dashed, "\delta"] & ~
\end{tikzcd}$
be an $\mathbb{E}$-triangle, $f : A \longrightarrow D$ be a morphism, and 
$\begin{tikzcd}
D \arrow[r,"d"] & E \arrow[r,"e"] & C \arrow[r,dashed,"f_*\delta"] & ~
\end{tikzcd}$ 
be an $\mathbb{E}$-triangle realizing $f_*\delta$. Then there is a morphism $g : B \longrightarrow E$ such that the following diagram
\begin{equation*}
\begin{tikzcd}[column sep=large, row sep=large]
A \arrow[r,"x"] \arrow[d,"f"'] & B \arrow[r,"y"] \arrow[d, dashed, "g"'] & C \arrow[r,dashed,"\delta"] \arrow[d,equal] & ~\\
D \arrow[r,"d"] & E \arrow[r,"e"] & C \arrow[r,dashed,"f_*\delta"] & ~
\end{tikzcd}
\end{equation*}
is a morphism of $\mathbb{E}$-triangles such that 
$\begin{tikzcd}
A \arrow[r,"\binom{-f}{x}"] & D\oplus B \arrow[r,"{(d~g)}"] & E \arrow[r,dashed,"e^*\delta"] & ~
\end{tikzcd}$ 
is an $\mathbb{E}$-triangle.
Then the following statements are equivalent:
\begin{enumerate}
\item[$(1)$] $\mathcal{C}$ satisfies $\mathrm{(ET4)}$ and $\mathrm{(ET4)^{op}}$.
\item[$(2)$] $\mathcal{C}$ satisfies $\mathrm{(ET0)}$, $\mathrm{(ET0)^{op}}$ and $\mathrm{(ET4}$-$\mathrm{2)}$.
\end{enumerate}
\end{lemma}

We call such $g$ a completion if it makes $(f,g,1_C)$ a morphism of $\mathbb{E}$-triangles.
The completion is good if 
$\begin{tikzcd}
A \arrow[r,"\binom{-f}{x}"] & D\oplus B \arrow[r,"{(d~g)}"] & E \arrow[r,dashed,"e^*\delta"] & ~
\end{tikzcd}$ 
is an $\mathbb{E}$-triangle. 
The existence of a completion follows from $\mathrm{(ET2)}$.

\begin{lemma}\label{lem5}
Let $(\mathcal{C},\mathbb{E}_{\mathcal{C}},\mathfrak{s}_{\mathcal{C}})$ be an extriangulated category.
Let $(\mathcal{D},\mathbb{E}_{\mathcal{D}})$ be a pair satisfying $\mathrm{(ET1)}$.
Suppose that $\mathcal{D}$ is idempotent-complete.
Let $F:\mathcal{C} \rightleftarrows \mathcal{D}:G$ be an adjunction ($F$ left adjoint and $G$ right adjoint) of extension-compatible functors.
Suppose that the stable monad $GF:\mathcal{C}\to \mathcal{C}$ is exact and that $G:\mathcal{D}\to \mathcal{C}$ is a stably separable functor. 
Then $G(x)$ is an inflation in $(\mathcal{C},\mathbb{E}_{\mathcal{C}},\mathfrak{s}_{\mathcal{C}})$ if and only if $x$ is an inflation in $(\mathcal{D},\mathbb{E}_{\mathcal{D}},\mathfrak{s}_{\mathcal{D}})$.
Dually, $G(y)$ is a deflation in $(\mathcal{C},\mathbb{E}_{\mathcal{C}},\mathfrak{s}_{\mathcal{C}})$ if and only if $y$ is a deflation in $(\mathcal{D},\mathbb{E}_{\mathcal{D}},\mathfrak{s}_{\mathcal{D}})$.
\end{lemma}

\begin{proof}
Sufficiency is immediate. We prove necessity.

Suppose that $G(x): G(A) \rightarrow G(B)$ is an inflation in $(\mathcal{C},\mathbb{E}_{\mathcal{C}},\mathfrak{s}_{\mathcal{C}})$. 
Then there is an $\mathbb{E}_{\mathcal{C}}$-triangle 
$\begin{tikzcd} 
G(A) \arrow[r, "G(x)"] & G(B) \arrow[r, "y"] & C \arrow[r, dashed, "\delta"] & ~
\end{tikzcd}$. 
That is, $\mathfrak{s}_{\mathcal{C}}(\delta)=[G(A) \overset{G(x)}{\longrightarrow} G(B)\overset{y}{\longrightarrow} C]$.
Since $F$ is exact, we have $\mathfrak{s}_{\mathcal{D}}(\Phi ^{F}(\delta))=[FG(A)\overset{FG(x)}{\longrightarrow} FG(B)\overset{F(y)}{\longrightarrow} F(C)]$.
Since $G:\mathcal{D}\to \mathcal{C}$ is a stably separable functor, $\epsilon$ has a section $\xi$.
We obtain the following commutative diagram with rows being sequences in $\mathfrak{s}_{\mathcal{D}}(\Phi ^{F}(\delta))$.
\[
\begin{tikzcd}[column sep=large, row sep=large]
FG(A) \arrow[r, "FG(x)"] \arrow[d, "e_1"'] 
&FG(B) \arrow[r, "F(y)"] \arrow[d, "e_2"]
&F(C)  \arrow[r, dashed,"\Phi ^{F}(\delta)"]  \arrow[d, "e_3"] &~\\
FG(A) \arrow[r, "FG(x)"]  
&FG(B) \arrow[r, "F(y)"] 
&F(C)  \arrow[r, dashed,"\Phi ^{F}(\delta)"]   &~
\end{tikzcd}.
\]
Here $e_1=1-\xi_{A} \epsilon_{A}$ and $e_2=1-\xi_{B} \epsilon_{B}$. The existence of $e_3$ follows from $\mathrm{(ET3)}$.
Then we can take $e_3$ to be an idempotent by $\mathbf{Lemma~\ref{lem3}}$. 
Moreover, $\epsilon_A=\operatorname{coker}(e_1)$ and $\epsilon_B=\operatorname{coker}(e_2)$. 
The morphism $f_3=\operatorname{coker}(e_3)$ exists since $\mathcal{D}$ is idempotent-complete. 
Then there is a morphism of sequences
\[
\begin{tikzcd}[column sep=large, row sep=large]
\Delta \arrow[d, "\partial_1 "]
&FG(A) \arrow[r, "FG(x)"] \arrow[d, "\epsilon_A"']
&FG(B) \arrow[r, "F(y)"] \arrow[d, "\epsilon_B"]
&F(C) \arrow[d, "f_3"] \arrow[r, dashed,"\mathrm{\Phi^{F}} (\delta)"] &~\\
\Delta_1 & A \arrow[r, "x"] & B \arrow[r, "c"] & X \arrow[r, dashed,"\theta"] & ~
\end{tikzcd},
\]
where $c$ and $\theta$ are the unique morphism and $\mathbb{E}_{\mathcal{D}}$-extension, respectively, that make the diagram commute and satisfy $\mathbb{E}_{\mathcal{D}}(F(C),\epsilon_A)(\Phi^F(\delta ))=\mathbb{E}_{\mathcal{D}}(f_3,A)(\theta )$.
Furthermore, the commutative diagram
\[
\begin{tikzcd}[column sep=large, row sep=large]
FG(A) \arrow[r, "FG(x)"] \arrow[d, "1-e_1"']
&FG(B) \arrow[r, "F(y)"] \arrow[d, "1-e_2"]
&F(C) \arrow[d, "1-e_3"] \arrow[r, dashed,"\mathrm{\Phi^{F}} (\delta)"] &~\\
FG(A) \arrow[r, "FG(x)"] 
&FG(B) \arrow[r, "F(y)"] 
&F(C) \arrow[r, dashed,"\mathrm{\Phi^{F}} (\delta)"] &~
\end{tikzcd},
\]
yields a morphism of sequences
\[
\begin{tikzcd}[column sep=large, row sep=large]
\Delta \arrow[d, "\partial_2"]
&FG(A) \arrow[r, "FG(x)"] \arrow[d, "f'_1"']
&FG(B)  \arrow[r, "F(y)"] \arrow[d, "f'_2"]
&F(C) \arrow[d, "f'_3"] \arrow[r, dashed,"\mathrm{\Phi^{F}} (\delta)"] & ~\\
\Delta_2 & A' \arrow[r, "x'"] & B' \arrow[r, "c'"] & X'\arrow[r, dashed,"\theta' "] & ~
\end{tikzcd}.
\]
Here $f'_i=\mathrm{coker}(1-e_i)$.
$x'$, $c'$ and $\theta'$ are the unique morphisms and $\mathbb{E}_{\mathcal{D}}$-extension, respectively, that make the above diagram commute and satisfy $\mathbb{E}_{\mathcal{D}}(F(C),f'_1)(\Phi^F(\delta ))=\mathbb{E}_{\mathcal{D}}(f'_3,A')(\theta' )$. 
We obtain the isomorphism of sequences
\[
\binom{\partial _1}{\partial _2}:\Delta \longrightarrow \Delta_1 \oplus \Delta _2.
\]
Thus, $\Delta_1$ is an $\mathbb{E}_{\mathcal{D}}$-triangle for $\theta \in \mathbb{E}_{\mathcal{D}}(X,A)$ by \cite[Lemma~2.11]{WWZZ}. 
This proves that $x: A \rightarrow B$ is an inflation.

Suppose that $G(y): G(B) \rightarrow G(C)$ is a deflation in $(\mathcal{C},\mathbb{E}_{\mathcal{C}},\mathfrak{s}_{\mathcal{C}})$. 
Then there is an $\mathbb{E}_{\mathcal{C}}$-triangle 
$\begin{tikzcd} 
A \arrow[r, "x"] & G(B) \arrow[r, "G(y)"] & G(C) \arrow[r, dashed, "\delta"] & ~
\end{tikzcd}$. 
That is, $\mathfrak{s}_{\mathcal{C}}(\delta)=[A \overset{x}{\longrightarrow} G(B)\overset{G(y)}{\longrightarrow} G(C)]$.
Since $F$ is exact, we have $\mathfrak{s}_{\mathcal{D}}(\Phi ^{F}(\delta))=[F(A)\overset{F(x)}{\longrightarrow} FG(B)\overset{FG(y)}{\longrightarrow} FG(C)]$.
Since $G:\mathcal{D}\to \mathcal{C}$ is a stably separable functor, $\epsilon$ has a section $\xi$. 
We obtain the following commutative diagram with rows being sequences in $\mathfrak{s}_{\mathcal{D}}(\Phi ^{F}(\delta))$.
\[
\begin{tikzcd}[column sep=large, row sep=large]
F(A) \arrow[r, "F(x)"] \arrow[d, "e_1"'] 
&FG(B) \arrow[r, "FG(y)"] \arrow[d, "e_2"]
&FG(C)  \arrow[r, dashed,"\Phi ^{F}(\delta)"]  \arrow[d, "e_3"] &~\\
F(A) \arrow[r, "F(x)"]  
&FG(B) \arrow[r, "FG(y)"] 
&FG(C)  \arrow[r, dashed,"\Phi ^{F}(\delta)"]   &~
\end{tikzcd},
\]
Here $e_2=1-\xi_{B} \epsilon_{B}$ and $e_3=1-\xi_{C} \epsilon_{C}$. The existence of $e_1$ follows from $\mathrm{(ET3)}^{\mathrm{op}}$.
Then we can take $e_1$ to be an idempotent by $\mathbf{Lemma~\ref{lem3}}$. 
Moreover, $\epsilon_B=\operatorname{coker}(e_2)$ and $\epsilon_C=\operatorname{coker}(e_3)$.
The morphism $f_1=\operatorname{coker}(e_1)$ exists since $\mathcal{D}$ is idempotent-complete. 
Then there is a morphism of sequences
\[
\begin{tikzcd}[column sep=large, row sep=large]
\Delta \arrow[d, "\partial_1 "]
&F(A) \arrow[r, "F(x)"] \arrow[d, "f_1"']
&FG(B) \arrow[r, "FG(y)"] \arrow[d, "\epsilon_B"]
&FG(C) \arrow[d, "\epsilon_C"] \arrow[r, dashed,"\mathrm{\Phi^{F}} (\delta)"] &~\\
\Delta_1 & X \arrow[r, "b"] & B \arrow[r, "y"] & C \arrow[r, dashed,"\theta"] & ~
\end{tikzcd},
\]
where $b$ and $\theta$ are the unique morphism and $\mathbb{E}_{\mathcal{D}}$-extension, respectively, that make the diagram commute and satisfy $\mathbb{E}_{\mathcal{D}}(FG(C),f_1)(\Phi^F(\delta ))=\mathbb{E}_{\mathcal{D}}(\epsilon_C,X)(\theta )$.
Furthermore, the commutative diagram
\[
\begin{tikzcd}[column sep=large, row sep=large]
F(A) \arrow[r, "F(x)"] \arrow[d, "1-e_1"']
&FG(B) \arrow[r, "FG(y)"] \arrow[d, "1-e_2"]
&FG(C) \arrow[d, "1-e_3"] \arrow[r, dashed,"\mathrm{\Phi^{F}} (\delta)"] &~\\
F(A) \arrow[r, "F(x)"] 
&FG(B) \arrow[r, "FG(y)"] 
&FG(C) \arrow[r, dashed,"\mathrm{\Phi^{F}} (\delta)"] &~
\end{tikzcd},
\]
yields a morphism of sequences
\[
\begin{tikzcd}[column sep=large, row sep=large]
\Delta \arrow[d, "\partial_2"]
&F(A) \arrow[r, "F(x)"] \arrow[d, "f'_1"']
&FG(B)  \arrow[r, "FG(y)"] \arrow[d, "f'_2"]
&FG(C) \arrow[d, "f'_3"] \arrow[r, dashed,"\mathrm{\Phi^{F}} (\delta)"] & ~\\
\Delta_2 & X' \arrow[r, "b'"] & B' \arrow[r, "y'"] & C'\arrow[r, dashed,"\theta' "] & ~
\end{tikzcd}.
\]
Here $f'_i=\mathrm{coker}(1-e_i)$. $b'$, $y'$ and $\theta'$ are the unique morphisms and $\mathbb{E}_{\mathcal{D}}$-extension, respectively, that make the above diagram commute and $\mathbb{E}_{\mathcal{D}}(FG(C),f'_1)(\Phi^F(\delta ))=\mathbb{E}_{\mathcal{D}}(f'_3,X')(\theta' )$. 
We obtain the isomorphism of sequences
\[
\binom{\partial _1}{\partial _2}:\Delta \longrightarrow \Delta_1 \oplus \Delta _2.
\]
Thus, $\Delta_1$ is an $\mathbb{E}_{\mathcal{D}}$-triangle for $\theta \in \mathbb{E}_{\mathcal{D}}(C,X)$ by \cite[Lemma~2.11]{WWZZ}. 
This proves that $y: B \rightarrow C$ is a deflation.
\end{proof}

\begin{proposition}\label{prop4}
Let $(\mathcal{C},\mathbb{E}_{\mathcal{C}},\mathfrak{s}_{\mathcal{C}})$ be an extriangulated category.
Let $(\mathcal{D},\mathbb{E}_{\mathcal{D}})$ be a pair satisfying $\mathrm{(ET1)}$.
Suppose that $\mathcal{D}$ is idempotent-complete.
Let $F:\mathcal{C} \rightleftarrows \mathcal{D}:G$ be an adjunction ($F$ left adjoint and $G$ right adjoint) of extension-compatible functors.
Suppose that the stable monad $GF:\mathcal{C}\to \mathcal{C}$ is exact and that $G:\mathcal{D}\to \mathcal{C}$ is a stably separable functor. 
Then $(\mathcal{D},\mathbb{E}_{\mathcal{D}},\mathfrak{s}_{\mathcal{D}})$ satisfies $\mathrm{(ET0)}$ and $\mathrm{(ET0)^{op}}$.
\end{proposition}

\begin{proof}
Let $x$ and $y$ be inflations in $\mathcal{D}$.
Then $G(x)$ and $G(y)$ are inflations in $\mathcal{C}$.
Hence $G(y \circ x)=G(y) \circ G(x)$ is an inflation in $\mathcal{C}$.
Hence, $y \circ x$ is an inflation in $\mathcal{D}$ by $\mathbf{Lemma~\ref{lem5}}$.
The argument for $(\text{ET0})^{\text{op}}$ is analogous.
\end{proof}

\subsection{From pre-extriangulated to extriangulated categories}

\begin{lemma}\label{lem6}
Let $(\mathcal{C},\mathbb{E}_{\mathcal{C}},\mathfrak{s}_{\mathcal{C}})$ be an extriangulated category. 
Let $(\mathcal{D},\mathbb{E}_{\mathcal{D}},\mathfrak{s}_{\mathcal{D}})$ be a pre-extriangulated category. 
Suppose that $G: \mathcal{D} \rightarrow \mathcal{C}$ is stably separable and exact.
For any morphism of $\mathbb{E}_{\mathcal{D}}$-triangles
\[
\begin{tikzcd}[column sep=large, row sep=large]
A \arrow[r,"x"] \arrow[d,"f"'] & B \arrow[r,"y"] \arrow[d, "g"'] & C \arrow[r,dashed,"\delta"] \arrow[d,equal] & ~\\
D \arrow[r,"d"] & E \arrow[r,"e"] & C \arrow[r,dashed,"{\mathbb{E}_{\mathcal{D}}(C,f)(\delta)}"] & ~
\end{tikzcd},
\]
the sequence
$\begin{tikzcd}
A \arrow[r,"\binom{-f}{x}"] & D\oplus B \arrow[r,"{(d~g)}"] & E \arrow[r, dashed, "{\mathbb{E}_{\mathcal{D}}(e,A)(\delta)}"] & ~
\end{tikzcd}$ is contravariantly short Yoneda exact.
That is, 
\[
\mathcal{D}(-,A)\overset{\mathcal{D}(-,\binom{-f}{x})}{\Longrightarrow} \mathcal{D}(-,D\oplus B)\overset{\mathcal{D}(-,(d~g))}{\Longrightarrow}
\mathcal{D}(-,E)
\]
\[
\overset{(\mathbb{E}_{\mathcal{D}}(e,A)(\delta))_\sharp }{\Longrightarrow}\mathbb{E}_{\mathcal{D}}(-,A)\overset{\mathbb{E}_{\mathcal{D}}(-,\binom{-f}{x})}{\Longrightarrow}\mathbb{E}_{\mathcal{D}}(-,D\oplus B)
\]
is exact.
\end{lemma}

\begin{proof}
The ``exactness'' of the sequence means that
\[
\mathcal{D}(X,A)\overset{\mathcal{D}(X,\binom{-f}{x})}{\longrightarrow} \mathcal{D}(X,D\oplus B)\overset{\mathcal{D}(X,(d~g))}{\longrightarrow}
\mathcal{D}(X,E)
\]
\[
\overset{((\mathbb{E}_{\mathcal{D}}(e,A)(\delta))_\sharp)_X }{\longrightarrow}\mathbb{E}_{\mathcal{D}}(X,A)\overset{\mathbb{E}_{\mathcal{D}}(X,\binom{-f}{x})}{\longrightarrow}\mathbb{E}_{\mathcal{D}}(X,D\oplus B)
\]
is exact in $Ab$ for any $X \in\mathcal{D}$.

\noindent \underline{Exactness at $\mathcal{D}(X,D\oplus B)$}

Since $g\circ x=d \circ f$, we have $(d~g) \circ \binom{-f}{x}=0$. Hence, $\mathcal{D}(-,(d~g)) \circ \mathcal{D}(-,\binom{-f}{x})=0$.

Let $\binom{c}{b} \in \mathcal{D}(X,D\oplus B)$ be a morphism satisfying $\mathcal{D}(X,(d~g))\binom{c}{b}=(d~g) \circ \binom{c}{b}=d \circ c + g \circ b=0$. 
Since $e \circ g \circ b=y \circ b=0$, there is a morphism $w \in\mathcal{D}(X, A)$ satisfying $b = x \circ w $.
Then $G(d) \circ G(c) + G(g) \circ G(b)=G(d) \circ G(c)+G(g) \circ G(x) \circ G(w)=G(d) \circ G(c)+G(d) \circ G(f) \circ G(w)=0$.
Since $(\mathcal{C},\mathbb{E}_{\mathcal{C}},\mathfrak{s}_{\mathcal{C}})$ is an extriangulated category,
we have a commutative diagram with a good completion $g_0$.
\[
\begin{tikzcd}[column sep=large, row sep=large]
G(A) \arrow[r,"G(x)"] \arrow[d,"G(f)"'] & G(B) \arrow[r,"G(y)"] \arrow[d, "g_0"'] & G(C) \arrow[r,dashed,"\Phi^G(\delta)"] \arrow[d,equal] & ~\\
G(D) \arrow[r,"G(d)"] & G(E) \arrow[r,"G(e)"] & G(C) \arrow[r,dashed,"{\Phi^G_{C,D} \circ \mathbb{E}_{\mathcal{D}}(C,f)(\delta)}"] & ~
\end{tikzcd}
\]
Thus, 
\[
\mathcal{C}(G(X),G(A)) \overset{\mathcal{C}(G(X),\binom{G(-f)}{G(x)})}{\longrightarrow}  \mathcal{C}(G(X), G(D)\oplus G(B)) \overset{\mathcal{C}(G(X),(G(d), g_0))}{\longrightarrow} \mathcal{C}(G(X),G(E))
\]
is exact.
It follows that $G(d) \circ G(c)+g_0 \circ G(x) \circ G(w)=G(d) \circ G(c)+g_0 \circ G(b)=0$. 
Then there is a morphism $a \in \mathcal{C}(G(X),G(A)) $ such that $ \binom{G(-f)}{G(x)} \circ a = \binom{G(c)}{G(b)}$.
Since $G$ is separable, we have $ \binom{-f}{x} \circ H_{X,A}(a) = \binom{c}{b}$. 
The desired morphism is $H_{X,A}(a)$.

\noindent \underline{Exactness at $\mathcal{D}(X,E)$}

$((\mathbb{E}_{\mathcal{D}}(e,A)(\delta))_\sharp)_X \circ \mathcal{D}(X,(d~g))=((\mathbb{E}_{\mathcal{D}}((d~g),A) \circ \mathbb{E}_{\mathcal{D}}(e,A)(\delta))_{\sharp })_{X}=((\mathbb{E}_{\mathcal{D}}((e \circ d~e \circ g),A)(\delta))_{\sharp })_{X}$.
Since $e \circ d=0$ and $\mathbb{E}_{\mathcal{D}}(e \circ g,A)(\delta)=0$, we have $((\mathbb{E}_{\mathcal{D}}(e,A)(\delta))_\sharp)_X \circ \mathcal{D}(X,(d~g))=0$.

Let $h \in \mathcal{D}(X,E)$ be a morphism satisfying $((\mathbb{E}_{\mathcal{D}}(e,A)(\delta))_\sharp)_X(h)=\mathbb{E}_{\mathcal{D}}(h,A) \circ \mathbb{E}_{\mathcal{D}}(e,A)(\delta)=\mathbb{E}_{\mathcal{D}}(e \circ h,A)(\delta)=0$. 
Then there is a morphism $w \in \mathcal{D}(X,B)$ satisfying $e \circ h=y \circ w$.
It follows that $e \circ h=e \circ g \circ w$.
$e \circ (h-g \circ w)=0$.
Then there is a morphism $v \in \mathcal{D}(X,D)$ satisfying $h-g \circ w=d \circ v$.
Hence, $h=d \circ v+g \circ w=(d~g) \circ \binom{v}{w}$.
The desired morphism is $\binom{v}{w}$.

\noindent \underline{Exactness at $\mathbb{E}_{\mathcal{D}}(X,A)$}

For any morphism $h \in \mathcal{D}(X,E)$, we have 
\[
\mathbb{E}_{\mathcal{D}}(X,\binom{-f}{x}) ( ((\mathbb{E}_{\mathcal{D}}(e,A)(\delta))_\sharp)_X(h))=\mathbb{E}_{\mathcal{D}}(X,\binom{-f}{x}) \circ \mathbb{E}_{\mathcal{D}}(h,A) \circ \mathbb{E}_{\mathcal{D}}(e,A)(\delta)
\]
Since $\mathbb{E}_{\mathcal{D}}(e,D) \circ \mathbb{E}_{\mathcal{D}}(C,f)(\delta)=0$ and $\mathbb{E}_{\mathcal{D}}(C,x)(\delta)=0$, we have 
\[
\mathbb{E}_{\mathcal{D}}(X,\binom{-f}{x}) ( ((\mathbb{E}_{\mathcal{D}}(e,A)(\delta))_\sharp)_X(h))=0.
\]
Hence, $\mathbb{E}_{\mathcal{D}}(X,\binom{-f}{x})  ((\mathbb{E}_{\mathcal{D}}(e,A)(\delta))_\sharp)_X=0$. 

Let $\theta \in \mathbb{E}_{\mathcal{D}}(X,A)$ be any extension satisfying $\mathbb{E}_{\mathcal{D}}(X,\binom{-f}{x})(\theta)=0$. 
Then $\mathbb{E}_{\mathcal{D}}(X,x)(\theta)=0$ and $\mathbb{E}_{\mathcal{D}}(X,f)(\theta)=0$.
There is a morphism $c \in \mathcal{D}(X,C)$ satisfying $\mathbb{E}_{\mathcal{D}}(c,A)(\delta)=\theta$.
Then $\mathbb{E}_{\mathcal{D}}(X,f) \circ \mathbb{E}_{\mathcal{D}}(c,A)(\delta)=\mathbb{E}_{\mathcal{D}}(c,D) \circ \mathbb{E}_{\mathcal{D}}(C,f)(\delta)=0$.
There is a morphism $v \in \mathcal{D}(X,E)$ satisfying $c=e \circ v$.
The desired morphism is $v$.
\end{proof}

\begin{lemma}\label{lem7}
Let $(\mathcal{C},\mathbb{E},\mathfrak{s})$ be a pre-extriangulated category. Let
\[
\begin{tikzcd} 
A \arrow[r, "x"] & B \arrow[r, "y"] & C \arrow[r, dashed, "\delta"] & ~
\end{tikzcd}
\]
be an $\mathbb{E}$-triangle, and let
\[
\begin{tikzcd} 
A \arrow[r, "x"] & B \arrow[r, "y'"] & E \arrow[r, dashed, "\theta"] & ~
\end{tikzcd}
\]
be contravariantly short Yoneda exact. Then 
$\begin{tikzcd} 
A \arrow[r, "x"] & B \arrow[r, "y'"] & E \arrow[r, dashed, "\theta"] & ~
\end{tikzcd}$ 
is an $\mathbb{E}$-triangle if and only if there is a morphism $i \colon C\to E$ satisfying
\[
i  \circ y = y',\quad \mathbb{E}(i, A)( \theta)=\delta.
\]
Every such $i$ is an isomorphism.
\end{lemma}

\begin{proof}
If 
$\begin{tikzcd} 
A \arrow[r, "x"] & B \arrow[r, "y'"] & E \arrow[r, dashed, "\theta"] & ~
\end{tikzcd}$ 
is an $\mathbb{E}$-triangle, $\mathrm{(ET3)}$ extends the identity square on $x$ to a morphism of triangles $(1_{A},1_{B},i)$. Its third component is an isomorphism by \cite[Corollary 3.6]{NP}, and satisfies the two displayed equations. Conversely, these equations make $\mathcal{C}(-,i)$ a morphism between the exact sequences of the two candidate triangles by \cite[Proposition 3.3]{NP}, with the identity on both end terms. Hence $\mathcal{C}(-,i)$ is an isomorphism by the five lemma. The Yoneda lemma then shows that $i$ is an isomorphism, so $\begin{tikzcd} 
A \arrow[r, "x"] & B \arrow[r, "y'"] & E \arrow[r, dashed, "\theta"] & ~
\end{tikzcd}$ 
is isomorphic to the $\mathbb{E}$-triangle. Then 
$\begin{tikzcd} 
A \arrow[r, "x"] & B \arrow[r, "y'"] & E \arrow[r, dashed, "\theta"] & ~
\end{tikzcd}$ 
is an $\mathbb{E}$-triangle by \cite[Lemma~3.6]{WWZZ}.
\end{proof}

We are now ready to prove that the pre-extriangulated category above satisfies $\mathrm{(ET4}$-$\mathrm{2)}$. 

\begin{proposition}\label{prop5}
Let $(\mathcal{C},\mathbb{E}_{\mathcal{C}},\mathfrak{s}_{\mathcal{C}})$ be an extriangulated category.
Let $(\mathcal{D},\mathbb{E}_{\mathcal{D}})$ be a pair satisfying $\mathrm{(ET1)}$.
Suppose that $\mathcal{D}$ is idempotent-complete.
Let $F:\mathcal{C} \rightleftarrows \mathcal{D}:G$ be an adjunction ($F$ left adjoint and $G$ right adjoint) of extension-compatible functors.
Suppose that the stable monad $GF:\mathcal{C}\to \mathcal{C}$ is exact and that $G:\mathcal{D}\to \mathcal{C}$ is a stably separable functor. 
Then $(\mathcal{D},\mathbb{E}_{\mathcal{D}},\mathfrak{s}_{\mathcal{D}})$ satisfies $\mathrm{(ET4}$-$\mathrm{2)}$.
\end{proposition}

\begin{proof}
Since $x\in \mathcal{D}(A, B)$ is an inflation in $(\mathcal{D},\mathbb{E}_{\mathcal{D}},\mathfrak{s}_{\mathcal{D}})$, we have that $G(x)\in \mathcal{C}(G(A), G(B))$ is an inflation in $(\mathcal{C},\mathbb{E}_{\mathcal{C}},\mathfrak{s}_{\mathcal{C}})$.
Then $\binom{G(-f)}{G(x)}\in \mathcal{C}(G(A) , G(D) \oplus G(B))$ is an inflation in $(\mathcal{C},\mathbb{E}_{\mathcal{C}},\mathfrak{s}_{\mathcal{C}})$ by \cite[Corollary~3.16]{NP}.
It follows that $G\binom{-f}{x}\in \mathcal{C}(G(A), G(D \oplus B))$ is an inflation in $(\mathcal{C},\mathbb{E}_{\mathcal{C}},\mathfrak{s}_{\mathcal{C}})$.
Hence, $\binom{-f}{x}\in \mathcal{D}( A , D \oplus B)$ is an inflation in $(\mathcal{D},\mathbb{E}_{\mathcal{D}},\mathfrak{s}_{\mathcal{D}})$ by $\mathbf{Lemma~\ref{lem5}}$.
Then $\mathfrak{s}_{\mathcal{D}}(\theta)=[A \overset{\binom{-f}{x}}{\longrightarrow}  D \oplus B \overset{(j~k)}{\longrightarrow}  Z ]$ and 
$\mathfrak{s}_{\mathcal{C}}(\Phi^G_{Z,A}(\theta))=[G(A) \overset{G\binom{-f}{x}}{\longrightarrow}  G(D \oplus B) \overset{G(j~k)}{\longrightarrow}  G(Z) ]
=[G(A) \overset{\binom{G(-f)}{G(x)}}{\longrightarrow}  G(D) \oplus G(B) \overset{(G(j)~G(k))}{\longrightarrow}  G(Z) ]$.
Since $\mathcal{C}$ is an extriangulated category, we have a good completion $g_0$ such that the following diagram is commutative.
\[
\begin{tikzcd}[column sep=large, row sep=large]
G(A) \arrow[r,"G(x)"] \arrow[d,"G(f)"'] & G(B) \arrow[r,"G(y)"] \arrow[d, dashed, "g_0"'] & G(C) \arrow[r,dashed,"\Phi^G_{C,A}(\delta)"] \arrow[d,equal] & ~\\
G(D) \arrow[r,"G(d)"] & G(E) \arrow[r,"G(e)"] & G(C) \arrow[r,dashed,"{\Phi_{C,D}^G \circ \mathbb{E}_{\mathcal{D}}(C,f) (\delta)}"] & ~
\end{tikzcd}.
\]
Then 
\[
\begin{tikzcd}[column sep=large, row sep=large]
G(A) \arrow[r, "\binom{G(-f)}{G(x)}"] & G(D) \oplus G(B) \arrow[r, "{(G(d)~g_0)}"] & G(E) \arrow[r, dashed, " {\Phi_{E,A}^G \circ \mathbb{E}_{\mathcal{D}}(e,A)(\delta)}"] & ~
\end{tikzcd}
\]
is an $\mathbb{E}_{\mathcal{C}}$-triangle by $\mathbf{Lemma~\ref{lem4}}$. Then we obtain the following commutative diagram
\[
\begin{tikzcd}[column sep=large, row sep=large]
G(A) \arrow[r, "\binom{G(-f)}{G(x)}"] \arrow[d, equal] & G(D) \oplus G(B) \arrow[r, "(G(j)~G(k))"] \arrow[d, equal] & G(Z) \arrow[d, "t"] \arrow[r, dashed, "\Phi^G_{Z,A}(\theta)"] & ~\\
G(A) \arrow[r, "\binom{G(-f)}{G(x)}"] & G(D) \oplus G(B) \arrow[r, "{(G(d)~g_0)}"] & G(E) \arrow[r, dashed, " {\Phi^G_{E,A} \circ \mathbb{E}_{\mathcal{D}}(e,A)(\delta)}"] & ~
\end{tikzcd}.
\]
By (ET3), there is a morphism $t \in \mathcal{C}(G(Z), G(E)) $ satisfying $t \circ G(j)=G(d)$, $t \circ G(k)=g_0$ and $\Phi^G_{Z,A}(\theta)=\mathbb{E}_{\mathcal{C}}(t,G(A)) \circ \Phi^G_{E,A} \circ \mathbb{E}_{\mathcal{D}}(e,A)(\delta)$.
Since $G$ is stably separable, we have $H_{Z,E}(t) \circ j=d$, $H_{Z,E}(t) \circ k=H_{B,E}(g_0)$ and $\theta=\mathbb{E}_{\mathcal{D}}(H_{Z,E}(t),A) \circ \mathbb{E}_{\mathcal{D}}(e,A) (\delta)$.
Thus, we obtain the following commutative diagram.
\[
\begin{tikzcd}[column sep=large, row sep=large]
A \arrow[r, "\binom{-f}{x}"] \arrow[d, equal] & D \oplus B \arrow[r, "(j~k)"] \arrow[d, equal] & Z \arrow[d, "H_{Z,E}(t)"] \arrow[r, dashed, "\theta"] & ~\\
A \arrow[r, "\binom{-f}{x}"] & D \oplus B \arrow[r, "{(d~H_{B,E}(g_0))}"] & E \arrow[r, dashed, " {\mathbb{E}_{\mathcal{D}}(e,A)(\delta)}"] & ~
\end{tikzcd}.
\]
Since $G$ is separable, $H_{B,E}(g_0)$ is a completion.
Hence, 
\[
\begin{tikzcd}[column sep=large, row sep=large]
A \arrow[r, "\binom{-f}{x}"] & D \oplus B \arrow[r, "{(d~H_{B,E}(g_0))}"] & E \arrow[r, dashed, " {\mathbb{E}_{\mathcal{D}}(e,A)(\delta)}"] & ~
\end{tikzcd}
\]
is contravariantly short Yoneda exact by $\mathbf{Lemma~\ref{lem6}}$.
It is an $\mathbb{E}_{\mathcal{D}}$-triangle by $\mathbf{Lemma~\ref{lem7}}$. 
Thus, $H_{B,E}(g_0)$ is a good completion.
\end{proof}

\begin{theorem}\label{thm2}
Let $(\mathcal{C},\mathbb{E}_{\mathcal{C}},\mathfrak{s}_{\mathcal{C}})$ be an extriangulated category.
Let $(\mathcal{D},\mathbb{E}_{\mathcal{D}})$ be a pair satisfying $\mathrm{(ET1)}$.
Suppose that $\mathcal{D}$ is idempotent-complete.
Let $F:\mathcal{C} \rightleftarrows \mathcal{D}:G$ be an adjunction ($F$ left adjoint and $G$ right adjoint) of extension-compatible functors.
Suppose that the stable monad $GF:\mathcal{C}\to \mathcal{C}$ is exact and that $G:\mathcal{D}\to \mathcal{C}$ is a stably separable functor. 
Then $(\mathcal{D},\mathbb{E}_{\mathcal{D}}, \mathfrak{s}_{\mathcal{D}})$ is an extriangulated category with conflations in $\mathfrak{s}_{\mathcal{D}}(\delta)$ to be precisely those sequences whose images under $G$ are conflations in $\mathfrak{s}_{\mathcal{C}}(\Phi^{G}(\delta))$.
Moreover, with this extriangulation both functors $F$ and $G$ become exact.
\end{theorem}

\begin{proof}
We proved that $(\mathcal{D},\mathbb{E}_{\mathcal{D}},\mathfrak{s}_{\mathcal{D}})$ satisfies $\mathrm{(ET0)}$ and $\mathrm{(ET0)^{op}}$ in $\mathbf{Proposition~\ref{prop4}}$ and $\mathrm{(ET4}$-$\mathrm{2)}$ in $\mathbf{Proposition~\ref{prop5}}$.
By $\mathbf{Lemma~\ref{lem4}}$, it satisfies $\mathrm{(ET4)}$ and $\mathrm{(ET4)^{op}}$.
Hence, it is an extriangulated category.
\end{proof}

\section{Equivariantization of extriangulated categories}

Throughout this section, $G$ denotes a finite group with unit $e$.
Let $(\mathcal{C},\mathbb{E},\mathfrak{s})$ be an extriangulated (resp. pre-extriangulated) category with a $G$-action.
To obtain an extriangulated (resp. pre-extriangulated) structure on the category $\mathcal{C}^G$ of equivariant objects, it is natural to ask that the action be compatible with the given extriangulated (resp. pre-extriangulated) structure.

\subsection{Admissible actions and invariant extensions}

\begin{definition}\label{def4.1}
A $G$-action $\{F_g,\varepsilon_{g,h}\}$ on $(\mathcal{C},\mathbb{E},\mathfrak{s})$ is \textit{admissible}, if for each $g\in G$, there is a natural isomorphism
\[
\Phi^{g}_{-,-} \colon \mathbb{E}(-,-) \Longrightarrow \mathbb{E}(F_g(-),\, F_g(-))
\]
such that
\begin{enumerate}
    \item For $\delta\in\mathbb{E}(C,A)$,
    $\mathfrak{s}(\delta)=[A\overset{x}{\longrightarrow}  B \overset{y}{\longrightarrow} C]$ 
    implies that $\mathfrak{s}(\Phi^{g}_{C,A}(\delta))=[F_{g} (A)\overset{F_{g}(x)}{\longrightarrow}  F_{g}(B) \overset{F_{g}(y)}{\longrightarrow} F_{g}(C)]$;

    \item For $g,h\in G$ and $\delta\in\mathbb{E}(C,A)$, we have
    \[
    \mathbb{E}(F_{g}F_{h}(C),\varepsilon_{g,h,A}) \circ \Phi^{g}_{F_h(C),F_h(A)} \circ \Phi^{h}_{C,A}(\delta)=\mathbb{E}(\varepsilon_{g,h,C},F_{gh}(A)) \circ \Phi^{gh}_{C,A}(\delta).
    \]
\end{enumerate}
\end{definition}

\begin{remark}
By the naturality of $\Phi ^{g}_{-,-}$, 
for $\delta\in\mathbb{E}(C,A)$, $a \in \mathcal{C}(A,A')$ and $c \in \mathcal{C}(C',C)$,
we have 
\[
\Phi ^{g}_{C,A'}  \circ \mathbb{E}(C,a)(\delta)= \mathbb{E}(F_g(C),F_g(a)) \circ \Phi^{g}_{C,A} ( \delta ),
\]
\[
\Phi ^{g}_{C',A} \circ \mathbb{E}(c,A)(\delta)=\mathbb{E}(F_g(c),F_g(A)) \circ \Phi^{g}_{C,A} ( \delta ).
\]
\end{remark}

\begin{proposition}\label{prop4.1}
Suppose that $G$ acts admissibly on $\mathcal{C}$. Let $(A,\alpha), (C,\gamma)\in \mathcal{C}^G$.
The assignment 
\[
\rho_g(\delta)= \mathbb{E}(\gamma_g,A) \circ \mathbb{E}(F_g(C),\alpha_g^{-1}) \circ \Phi^{g}_{C,A}(\delta)
\]
defines a $G$-action on $\mathbb{E}(C,A)$ satisfying $\rho_g\rho_h = \rho_{gh}$, $\rho_e= \mathrm{id}_{\mathbb{E}(C,A)}$.
Moreover, $\rho_g$ is also an isomorphism of abelian groups.
\end{proposition}

\begin{proof}
We verify that $\rho_g$ is well-defined. For $\delta \in \mathbb{E}(C,A)$, we have
\begin{align*}
&\rho_g\rho_h(\delta) \\
=& \rho_g( \mathbb{E}(\gamma_h,A) \circ \mathbb{E}(F_h(C),\alpha_h^{-1}) \circ \Phi^{h}_{C,A}(\delta)) \\
=& \mathbb{E}(\gamma_g,A) \circ \mathbb{E}(F_g(C),\alpha_g^{-1})( \Phi^{g}_{C,A}( \mathbb{E}(\gamma_h,A) \circ \mathbb{E}(F_h(C),\alpha_h^{-1}) \circ \Phi^{h}_{C,A}(\delta))) \\
=&  \mathbb{E}(F_g (\gamma_h) \circ \gamma_g,A) \circ \mathbb{E}(F_gF_h(C),\alpha_g^{-1}\circ F_g (\alpha_h^{-1})) ( \Phi^{g}_{F_h(C),F_h(A)}  \circ \Phi^{h}_{C,A}(\delta) ) \\
=& \mathbb{E}(\varepsilon_{g,h}\circ F_g (\gamma_h) \circ \gamma_g,A) \circ \mathbb{E}(F_{gh}(C),\alpha_g^{-1}\circ F_g (\alpha_h^{-1})\circ \varepsilon_{g,h}^{-1})  \circ \Phi^{gh}_{C,A}(\delta) \\
=& \mathbb{E}(\gamma _{gh},A) \circ \mathbb{E}(F_{gh}(C),\alpha_{gh}^{-1}) \circ \Phi^{gh}_{C,A}(\delta) \\
=& \rho_{gh}(\delta).
\end{align*}
Since each $\rho_g$ is an isomorphism of abelian groups and $\rho_e^2=\rho_e$, we have $\rho_e=\mathrm{id}_{\mathbb{E}(C,A)}$.
Thus, the assignment $g\mapsto\rho_g$ defines a $G$-action on $\mathbb{E}(C,A)$.
\end{proof}

Let 
\[
\mathbb{E}^G(-,-):=\mathbb{E}(\omega(-),\omega(-))^G
\]
where $\omega$ denotes the forgetful functor. There is a natural transformation 
\[
\Phi^\omega_{-,-} \colon \mathbb{E}^G(-,-) \Longrightarrow \mathbb{E}(\omega(-), \omega(-))
\]
such that for all $(A,\alpha),(C,\gamma) \in \mathcal{C}^{G}$, $\Phi^\omega_{(C,\gamma),(A,\alpha)} \colon \mathbb{E}^G((C,\gamma),(A,\alpha)) \longrightarrow \mathbb{E}(C, A)$ is an embedding.

\begin{proposition}\label{prop4.2}
Suppose $G$ acts admissibly on $\mathcal{C}$.
Then $\mathbb{E}^G\colon (\mathcal{C}^{G})^{\mathrm{op}} \times \mathcal{C}^G \longrightarrow Ab$ is a biadditive functor.
\end{proposition}

\begin{proof}
An element $\delta$ lies in $\mathbb{E}^G((C,\gamma),(A,\alpha))$ if and only if
\[
\rho_g(\delta)=\delta  \quad \text{for all }g\in G.
\]
That is, 
\[
\mathbb{E}(C,\alpha_g) (\delta)=\mathbb{E}(\gamma_g,F_g(A)) \circ \Phi^g_{C,A}(\delta) \quad \text{for all }g\in G.
\]
Define 
\[
D_g(\delta):=\mathbb{E}(C,\alpha_g) (\delta)-\mathbb{E}(\gamma_g,F_g(A)) \circ \Phi^g_{C,A}(\delta).
\]
Here $D_g\colon \mathbb{E}(C,A)\to \mathbb{E}(C,F_g A)$ is a homomorphism of abelian groups.
Consequently,
\[
\mathbb{E}^G((C,\gamma),(A,\alpha))=\bigcap_{g\in G}\ker D_g,
\]
which is an abelian group.

Let $a\colon (A,\alpha) \longrightarrow (A',\alpha')$ be a morphism in $\mathcal{C}^G$, and let $\delta\in \mathbb{E}^G((C,\gamma),(A,\alpha))$.
We verify the functoriality of the second variable.
For $\mathbb{E}^G((C,\gamma),a)(\delta)$, we have
\begin{align*}
&\mathbb{E}(\gamma_g,A') \circ \mathbb{E}(F_g(C),\alpha_g'^{-1}) \circ \Phi^g_{C,A'} (\mathbb{E}(C,a)(\delta))\\
=& \mathbb{E}(\gamma_g,A') \circ \mathbb{E}(F_g(C),\alpha_g'^{-1}) \circ \mathbb{E}(F_g(C),F_g(a)) \circ \Phi^g_{C,A}(\delta) \\
=& \mathbb{E}(\gamma_g,A') \circ \mathbb{E}(F_g(C),\alpha_g'^{-1}) \circ \mathbb{E}(F_g(C),F_g(a)) \circ\mathbb{E}(\gamma_g^{-1},F_g(A)) \circ \mathbb{E}(C,\alpha_g)(\delta) \\
=& \mathbb{E}(C,\alpha'^{-1}_g\circ F_g (a) \circ \alpha_g)(\delta) \\
=& \mathbb{E}(C,a)(\delta).
\end{align*}
Hence, $\mathbb{E}^G((C,\gamma),a)(\delta) \in \mathbb{E}^G((C,\gamma),(A',\alpha'))$. 
The second variable of $\mathbb{E}^G$ is covariant, which follows from $\mathbb{E}$.
Moreover, 
\[
\mathbb{E}^G((C,\gamma),\mathrm{id}_{(A,\alpha)})=\mathrm{id}_{\mathbb{E}^G((C,\gamma),(A,\alpha))}.
\]
Dually, the first variable follows.
Thus $\mathbb{E}^G(-,-)$ is a functor.
$\mathbb{E}^G$ is biadditive, which also follows from $\mathbb{E}$.
\end{proof}

\subsection{Stable separability of the forgetful functor}

\begin{lemma}\label{lem4.1}
Suppose that $G$ acts admissibly on $(\mathcal{C},\mathbb{E},\mathfrak{s})$. 
Then the induction functor $\mathrm{Ind} : \mathcal{C} \rightarrow \mathcal{C}^G$ is extension-compatible.
\end{lemma}

\begin{proof}
Let 
\[
\Phi^{\mathrm{Ind}}_{-,-}:=\oplus _{g\in G} \Phi^{g}_{-,-}.
\]
$\mathrm{Ind}(A)=(\oplus _{g\in G}F_g (A),\lambda^A )$ and $\mathrm{Ind}(C)=(\oplus _{g\in G}F_g (C),\lambda^C )$ are $G$-equivariant objects in $\mathcal{C}^G$.
For $\delta \in \mathbb{E}(C,A)$, a direct calculation shows that
\begin{align*}
&\mathbb{E}(\oplus _{g\in G}F_g (C),\lambda^A_h)(\oplus _{g\in G}\Phi^g_{C,A}(\delta)) \\
=&\mathbb{E}(\lambda^C_h,F_h(\oplus _{g\in G}F_g (A))) \circ \Phi^h_{\oplus _{g\in G}F_g(C),\oplus _{g\in G}F_g(A)}(\oplus _{g\in G}\Phi^g_{C,A}(\delta)),
\end{align*}
for all $h\in G$.
It follows that $\Phi^{\mathrm{Ind}}_{C,A}(\delta ) \in \mathbb{E}^G(\mathrm{Ind}(C),\mathrm{Ind}(A))$ by $\mathbf{Proposition~\ref{prop4.1}}$ and the definition of $\mathbb{E}^G$.
Hence, $\Phi^{\mathrm{Ind}}_{-,-}:\mathbb{E}(-,-) \rightarrow \mathbb{E}^G(\mathrm{Ind}(-),\mathrm{Ind}(-))$ is a natural transformation.
\end{proof}

\begin{lemma}\label{lem4.2}
Suppose that $G$ acts admissibly on $(\mathcal{C},\mathbb{E},\mathfrak{s})$ with $|G|$ invertible in $\mathcal{C}$. 
Then $\omega : \mathcal{C}^G \rightarrow \mathcal{C}$ is stably separable.
\end{lemma}

\begin{proof}
Since $|G|$ is invertible in $\mathcal{C}$, $\omega$ is separable with retractions 
\[
H = H_{(A,\alpha),(B,\beta)}\colon \mathcal{C}(\omega(A,\alpha), \omega(B,\beta)) \longrightarrow \mathcal{C}^G((A,\alpha),(B,\beta))
\] 
of the group homomorphisms induced by $\omega$ on morphisms by $\mathbf{Example~\ref{ex1}}$.
Let $(A,\alpha),(A',\alpha'),(C,\gamma ),(C',\gamma' ) \in \mathcal{C}^G$ and $\delta \in \mathbb{E}(\omega(C,\gamma ),\omega(A,\alpha )) $. 
Define 
\begin{align*}
\Gamma_{(C,\gamma),(A,\alpha)}(\delta)=&\frac{1}{|G|}\sum_{g\in G}\rho_g(\delta)\\
=& \frac{1}{| G | } \sum _{g\in G}\mathbb{E}(\gamma_g,A) \circ \mathbb{E}(F_g(C),\alpha_g^{-1}) \circ \Phi^{g}_{C,A}(\delta).
\end{align*}
For any $\delta \in \mathbb{E}^G((C,\gamma ),(A,\alpha ))$, $a:A \rightarrow A'$ and $c: C' \rightarrow C$,
we have
\begin{align*}
 &\Gamma_{(C,\gamma),(A,\alpha)} \circ \Phi_{(C,\gamma),(A,\alpha)}^\omega(\delta)\\
=& \Gamma_{(C,\gamma),(A,\alpha)}(\delta) \\
=& \frac{1}{|G|}\sum_{g\in G}\rho_g(\delta) \\
=& \frac{1}{|G|}\sum_{g\in G}\delta \\
=& \frac{1}{|G|}|G|\delta \\
=& \delta.
\end{align*}
\begin{align*}
 &\Gamma_{(C,\gamma),(A',\alpha')} \circ \mathbb{E}(C,a) \circ \Phi_{(C,\gamma),(A,\alpha)}^\omega(\delta)\\
=& \frac{1}{|G|}\sum_{g\in G}\rho_g(\mathbb{E}(C,a)(\delta)) \\
=& \frac{1}{|G|}\sum_{g\in G} \mathbb{E}(\gamma_g,A') \circ \mathbb{E}(F_g(C),(\alpha_g')^{-1})
  \circ \Phi_{C,A'}^g \circ \mathbb{E}(C,a)(\delta) \\
=& \frac{1}{|G|}\sum_{g\in G} \mathbb{E}(\gamma_g,A') \circ \mathbb{E}(F_g(C),(\alpha_g')^{-1})
  \circ \mathbb{E}(F_g(C),F_g(a)) \circ \Phi_{C,A}^g(\delta) \\
=& \frac{1}{|G|}\sum_{g\in G} \mathbb{E}(\gamma_g,A')
  \circ \mathbb{E}(F_g(C),(\alpha_g')^{-1}\circ F_g(a))
  \circ \Phi_{C,A}^g(\delta) \\
=& \frac{1}{|G|}\sum_{g\in G} \mathbb{E}(C,(\alpha_g')^{-1}\circ F_g(a))
  \circ \mathbb{E}(\gamma_g,F_g(A)) \circ \Phi_{C,A}^g(\delta) \\
=& \frac{1}{|G|}\sum_{g\in G} \mathbb{E}(C,(\alpha_g')^{-1}\circ F_g(a))
  \circ \mathbb{E}(C,\alpha_g)(\delta) \\
=& \frac{1}{|G|}\sum_{g\in G} \mathbb{E}(C,(\alpha_g')^{-1}\circ F_g(a)\circ \alpha_g)(\delta) \\
=& \mathbb{E}(C,\frac{1}{|G|}\sum_{g\in G}(\alpha_g')^{-1}\circ F_g(a)\circ \alpha_g)(\delta) \\
=& \mathbb{E}(C,H_{(A,\alpha),(A',\alpha')}(a))(\delta) \\
=& \mathbb{E}^G((C,\gamma),H_{(A,\alpha),(A',\alpha')}(a))(\delta).
\end{align*}
Dually, 
\[
\Gamma_{(C',\gamma'),(A,\alpha)} \circ \mathbb{E}(c,\omega(A,\alpha )) \circ \Phi^\omega_{(C,\gamma),(A,\alpha)}(\delta)=\mathbb{E}^G(H_{(C',\gamma'),(C,\gamma)}(c),(A,\alpha ))(\delta).
\]

\end{proof}

\subsection{Extriangulated structures on equivariant categories}

\begin{theorem}
Let $(\mathcal{C},\mathbb{E},\mathfrak{s})$ be an extriangulated category.
Suppose that $G$ acts admissibly on $(\mathcal{C},\mathbb{E},\mathfrak{s})$ with $|G|$ invertible in $\mathcal{C}$. 
Then $(\mathcal{C}^G, \mathbb{E}^G,\mathfrak{s}^G)$ is an extriangulated category, where
\[
\mathbb{E}^G(-,-)=\mathbb{E}(\omega(-),\omega(-))^G.
\]
For any extension $\delta \in \mathbb{E}^G((C, \gamma), (A, \alpha))$, 
a sequence 
\[
\begin{tikzcd}[column sep=large, row sep=large]
(A, \alpha) \arrow[r, "x"] & (B,\beta) \arrow[r, "y"] & (C, \gamma)
\end{tikzcd}
\]
realizes $\delta$ if and only if
\[
\begin{tikzcd}[column sep=large, row sep=large]
A \arrow[r, "x"] & B \arrow[r, "y"] & C
\end{tikzcd}
\]
realizes $\delta \in \mathbb{E}(C,A)$.
Moreover, the induction functor $\mathrm{Ind}$ and the forgetful functor $\omega$ are exact.
\end{theorem}

\begin{proof}
\noindent\textit{Step 1. The idempotent-complete case.}
We show  that $(\mathcal{C}^G,\mathbb{E}^G,\mathfrak{s}^G)$ is an extriangulated category under an additional assumption that $\mathcal{C}$ is idempotent-complete.

$(\mathcal{C}^G,\mathbb{E}^G)$ is a pair satisfying $\mathrm{(ET1)}$ by $\mathbf{Proposition~\ref{prop4.2}}$.
$\mathrm{Ind}:\mathcal{C} \rightleftarrows \mathcal{C}^G:\omega$ is an adjunction ($\mathrm{Ind}$ left adjoint and $\omega$ right adjoint) of extension-compatible functors by $\mathbf{Lemma~\ref{lem4.1}}$.
The unit is $\eta_A =(i_{e})_{A} \circ u_A^{-1}$, where $u_A: F_{e}(A) \rightarrow A$ denotes the unit of the action and $(i_{e})_{A}: F_e(A) \rightarrow \oplus _{g\in G}F_g(A)$ denotes the embedding. 
Applying $\mathbf{Proposition~\ref{prop4.1}}$ to the restriction of the action to the trivial subgroup $\{e\}$, 
we have $\rho_e=\mathrm{id}_{\mathbb{E}(C,A)}$. 
Then
\begin{align*}
 &\mathbb{E}(\eta_{C},\omega \mathrm{Ind} (A)) \circ  \Phi ^{\omega}_{\mathrm{Ind}(C),\mathrm{Ind}(A)} \circ   \Phi^{\mathrm{Ind}}_{C,A} \\
=&\mathbb{E}((i_{e})_{C} \circ u_C^{-1},\omega \mathrm{Ind} (A)) \circ \oplus _{g\in G} \Phi^{g}_{C,A}\\
=&\mathbb{E}(u_C^{-1},\oplus _{g\in G} F_g(A)) \circ \mathbb{E}((i_{e})_{C},\oplus _{g\in G} F_g(A)) \circ \oplus _{g\in G} \Phi^{g}_{C,A}\\
=&\mathbb{E}(C, (i_{e})_{A}) \circ  \mathbb{E}(u_C^{-1},F_e(A)) \circ \Phi^{e}_{C,A}\\
=&\mathbb{E}(C, (i_{e})_{A}) \circ  \mathbb{E}(C,u_A^{-1})\\
=&\mathbb{E}(C, (i_{e})_{A} \circ u_A^{-1})\\
=&\mathbb{E}(C,\eta_{A}).
\end{align*}
The counit is $\epsilon_{(A,\alpha)} =(\alpha _{g}^{-1} )_{g \in G}$.
Since $\rho_g(\delta)=\delta$ for all $\delta \in \mathbb{E}^G((C,\gamma),(A,\alpha))$ by $\mathbf{Proposition~\ref{prop4.1}}$, we have
\[
\mathbb{E}^G(\mathrm{Ind} \omega(C,\gamma),\epsilon_{(A,\alpha)})  \circ \Phi^{\mathrm{Ind}}_{C, A}  \circ  \Phi ^{\omega}_{(C,\gamma),(A,\alpha)}  =\mathbb{E}^G(\epsilon_{(C,\gamma)},(A,\alpha)).
\] 
The stable monad $\omega \mathrm{Ind}:\mathcal{C} \rightarrow \mathcal{C}$ is exact.
$\omega$ is stably separable by $\mathbf{Lemma~\ref{lem4.2}}$. 
Since $\mathcal{C}$ is idempotent-complete, so is $\mathcal{C}^G$ by \cite[Lemma~2.14]{Sun}.
Define $\mathfrak{s}^G$ to be a correspondence that associates a set of sequences to each $\mathbb{E}^G$-extension $\delta \in \mathbb{E}^G((C,\gamma),(A,\alpha))$. 
The sequences in $\mathfrak{s}^G(\delta)$ are precisely those whose images under $\omega$ are conflations in $\mathfrak{s}(\Phi^\omega_{(C,\gamma),(A,\alpha)}(\delta))$.
More precisely, for a sequence $(A,\alpha) \overset{x}{\longrightarrow}  (B,\beta) \overset{y}{\longrightarrow} (C,\gamma) $ in $\mathcal{C}^G$,
the sequence $(A,\alpha) \overset{x}{\longrightarrow}  (B,\beta) \overset{y}{\longrightarrow} (C,\gamma) $ belongs to $\mathfrak{s}^{G}(\delta)$ 
if and only if $\mathfrak{s}(\Phi^\omega_{(C,\gamma),(A,\alpha)}(\delta))=[\omega(A,\alpha) \overset{\omega(x)}{\longrightarrow}  \omega(B,\beta) \overset{\omega(y)}{\longrightarrow} \omega(C,\gamma) ]$.
Hence, $(\mathcal{C}^G,\mathbb{E}^G, \mathfrak{s}^G)$ is an extriangulated category by $\mathbf{Theorem~\ref{thm2}}$.

\noindent\textit{Step 2. Removing the idempotent-completeness assumption.}
We show that $(\mathcal{C}^G,\mathbb{E}^G,\mathfrak{s}^G)$ is an extriangulated category without assuming that $\mathcal{C}$ is idempotent-complete.

Let $\widehat{\mathcal{C}}$ be the idempotent completion of $\mathcal{C}$.
Then $(\widehat{\mathcal{C}}, \widehat{\mathbb{E}},\widehat{\mathfrak{s}})$ is an extriangulated category by \cite[Theorem~3.21]{Msa}, where $\widehat{\mathbb{E}}((C,q),(A,p))=\mathrm{Im}(\mathbb{E}(q,p))$.
Moreover, the embedding
$\iota_{\mathcal{C}}\colon
\mathcal{C}\rightarrow\widehat{\mathcal{C}}$
is an exact functor.
The associated natural transformation $\Phi^{\iota_{\mathcal{C}}}_{-,-} \colon \mathbb{E}(-,-)\Rightarrow \widehat{\mathbb{E}}(\iota_{\mathcal{C}}(-),\iota_{\mathcal{C}}(-))$ is a canonical natural isomorphism.
Indeed, we have $\mathbb{E}(C,A) =\widehat{\mathbb{E}}((C,\mathrm{id}_C), (A,\mathrm{id}_A))$.
Let
\[
\widehat{F}_g(A,p)=(F_g(A),F_g(p)) \quad \text{and} \quad \widehat{F}_g(f)=F_g(f) 
\]
with the natural isomorphisms 
\[
\widehat{\varepsilon}_{g,h,(A,p)}=\varepsilon_{g,h,A}\circ F_gF_h(p).
\]
By the naturality of $\Phi^g_{-,-}$, we have $\Phi^g_{C,A}\circ\mathbb{E}(q,p)=\mathbb{E}(F_g(q),F_g(p))\circ\Phi^g_{C,A}$.
Hence, $\Phi^g_{-,-}$ induces a natural isomorphism 
\[
\widehat{\Phi}^g_{(C,q),(A,p)} \colon \widehat{\mathbb{E}}((C,q),(A,p)) \rightarrow \widehat{\mathbb{E}} (\widehat{F}_g(C,q),\widehat{F}_g(A,p)).
\]
It follows from the definition of $\widehat{\mathfrak{s}}$ and the exactness of $F_g$ that $(\widehat{F}_g,\widehat{\Phi}^g_{-,-})$ is an exact functor.
Moreover, the compatibility of
$\widehat{\varepsilon}_{g,h}$ with extensions follows
from that of $\varepsilon_{g,h}$.
Thus, the induced action of $G$ on
$\widehat{\mathcal{C}}$ is admissible.
Since $|G|$ is invertible in $\mathcal{C}$, it is also invertible in $\widehat{\mathcal{C}}$.
By the idempotent-complete case proved above, $(\widehat{\mathcal{C}}^G,\widehat{\mathbb{E}}^G, \widehat{\mathfrak{s}}^G)$ is an extriangulated category.
There is an induced functor 
\[
\iota_{\mathcal{C}}^G\colon \mathcal{C}^G \longrightarrow \widehat{\mathcal{C}}^G
\]
given by $\iota_{\mathcal{C}}^G(A,\alpha)=((A,\mathrm{id}_A),\widehat{\alpha})$ where $\iota_{\mathcal{C}}(\alpha_g)=\widehat{\alpha}_g$ for all $g\in G$, 
and $\iota_{\mathcal{C}}^G(f)=f$.
Hence, it is fully faithful.
For $\delta \in \mathbb{E}(C, A)^{G}$, we have $\delta \in \widehat{\mathbb{E}}((C,\mathrm{id}_C),(A,\mathrm{id}_A))^{G}$.
Then $\delta \in \widehat{\mathbb{E}}^{G}(((C,\mathrm{id}_C),\widehat{\gamma}),((A,\mathrm{id}_A),\widehat{\alpha}))$.
Moreover, we have
\begin{align*}
 &\widehat{\mathbb{E}}^G(\iota_{\mathcal{C}}^G(C,\gamma),\iota_{\mathcal{C}}^G(A,\alpha))\\
=&\widehat{\mathbb{E}}((C,\mathrm{id}_C),(A,\mathrm{id}_A))^G\\
=&\mathbb{E}(C,A)^G\\
=&\mathbb{E}^G((C,\gamma),(A,\alpha)).
\end{align*}
There is a canonical natural isomorphism
\[
\Phi^{\iota_{\mathcal{C}}^G}_{-,-} \colon \mathbb{E}^G(-,-)\Longrightarrow \widehat{\mathbb{E}}^G(\iota_{\mathcal{C}}^G(-),\iota_{\mathcal{C}}^G(-)).
\]
For $\delta \in \widehat{\mathbb{E}}^{G}(((C,\mathrm{id}_C),\widehat{\gamma}),((A,\mathrm{id}_A),\widehat{\alpha}))$,
let $\widehat{\mathfrak{s}}^G(\delta)=[((A,\mathrm{id}_A),\widehat{\alpha})\overset{x}{\longrightarrow} ((X,e),\widehat{\lambda}) \overset{y}{\longrightarrow}  ((C,\mathrm{id}_C),\widehat{\gamma}) ]$.
Let $\mathfrak{s}(\delta )=[A \overset{x'}{\longrightarrow} B \overset{y'}{\longrightarrow}  C ]$.
Then $\widehat{\mathfrak{s}}(\delta )=[(A,\mathrm{id}_A)\overset{x'}{\longrightarrow} (B,\mathrm{id}_B) \overset{y'}{\longrightarrow}  (C,\mathrm{id}_C) ]$.
Since $\omega : \widehat{\mathcal{C}}^G \rightarrow \widehat{\mathcal{C}}$ is exact, there is an isomorphism 
\[
t: (B,\mathrm{id}_B) \rightarrow (X,e)
\] 
in $\widehat{\mathcal{C}}$ such that $t \circ x'=x$ and $y \circ t=y'$.
Define $\widehat{\beta}_{g} := \widehat{F}_g(t^{-1}) \circ \widehat{\lambda}_g \circ t$.
Hence, $((B,\mathrm{id}_B),\widehat{\beta}) \in \widehat{\mathcal{C}}^G$.
Since $\iota_{\mathcal{C}}$ is fully faithful, there exists a unique isomorphism $\beta_g\colon B\rightarrow F_g(B)$ such that $\iota_{\mathcal{C}}(\beta_g)=\widehat{\beta}_g$.
It follows from the compatibility of $\widehat{\lambda}$ that $\beta=(\beta_g)_{g\in G}$ defines a $G$-equivariant structure on $B$.
Moreover, by the definition of $\widehat{\beta}_g$,
we have $\widehat{F}_g(t)\circ\widehat{\beta}_g=\widehat{\lambda}_g\circ t$.
Thus, $t$ induces an isomorphism 
\[
\widehat{t}: \iota_{\mathcal{C}}^G(B,\beta) \longrightarrow ((X,e),\widehat{\lambda}) 
\]
in $\widehat{\mathcal{C}}^G$.
It follows that the essential image of the fully faithful functor $\iota _{\mathcal{C}}^G$ is extension-closed.
We define $\widetilde{\mathfrak{s}}^G$ by the following equivalence:
\[
\widetilde{\mathfrak{s}}^G(\delta)=[(A,\alpha)\overset{x}{\longrightarrow} (B,\beta) \overset{y}{\longrightarrow}  (C, \gamma) ]
\]
if and only if 
\[
\widehat{\mathfrak{s}}^G(\Phi^{\iota_{\mathcal{C}}^G}_{(C, \gamma),(A,\alpha)}(\delta))=[\iota_{\mathcal{C}}^G(A,\alpha)\overset{\iota_{\mathcal{C}}^G(x)}{\longrightarrow} \iota_{\mathcal{C}}^G(B,\beta) \overset{\iota_{\mathcal{C}}^G(y)}{\longrightarrow}  \iota_{\mathcal{C}}^G(C, \gamma) ].
\]
Hence, $(\mathcal{C}^G, \mathbb{E}^G,\widetilde{\mathfrak{s}}^G)$ is an extriangulated category such that $\iota_{\mathcal{C}}^G$ is exact by \cite[Remark 2.18]{NP}.
Then the equality above is equivalent to 
\[
\widehat{\mathfrak{s}}(\Phi^{\omega}_{((C,\mathrm{id}_C),\widehat{\gamma}),((A,\mathrm{id}_A),\widehat{\alpha})} \circ \Phi^{\iota_{\mathcal{C}}^G}_{(C, \gamma),(A,\alpha)}(\delta))=[\omega \iota_{\mathcal{C}}^G(A,\alpha)\overset{\omega \iota_{\mathcal{C}}^G(x)}{\longrightarrow} \omega \iota_{\mathcal{C}}^G(B,\beta) \overset{\omega \iota_{\mathcal{C}}^G(y)}{\longrightarrow}  \omega \iota_{\mathcal{C}}^G(C, \gamma) ].
\]
It is equivalent that 
\[
\widehat{\mathfrak{s}}(\Phi^{\iota_{\mathcal{C}}}_{C,A} \circ \Phi^\omega_{(C,\gamma),(A,\alpha)} (\delta))=[\iota_{\mathcal{C}} \omega(A,\alpha)\overset{\iota_{\mathcal{C}} \omega(x)}{\longrightarrow} \iota_{\mathcal{C}} \omega(B,\beta) \overset{\iota_{\mathcal{C}} \omega(y)}{\longrightarrow}  \iota_{\mathcal{C}} \omega(C, \gamma) ].
\]
It is equivalent that 
\[
\mathfrak{s}(\Phi^{\omega}_{(C,\gamma),(A,\alpha)} (\delta))=[A \overset{x}{\longrightarrow} B \overset{y}{\longrightarrow}  C ].
\]
Thus, conflations in $\widetilde{\mathfrak{s}}^G(\delta)$ are precisely those sequences whose images under $\omega$ are conflations in $\mathfrak{s}(\Phi^{\omega}_{(C,\gamma),(A,\alpha)}(\delta))$.
Hence, the realization $\widetilde{\mathfrak{s}}^G$ coincides with the correspondence of $\mathfrak{s}^G$ defined in \textit{step 1}.
By the above characterization of $\mathfrak{s}^G$, the forgetful functor $\omega$ is exact.
Since $\omega\mathrm{Ind}=\oplus_{g\in G}F_g$ is exact, the same characterization shows that $\mathrm{Ind}$ is exact.
\end{proof}

\section*{Acknowledgments}

J. Chen and J. Wu were supported by the National Natural Science Foundation of China (Grants No. 12371040).


\newpage

\begin{thebibliography}{WWZZ}

\bibitem[BS]{BS} P. Balmer and M. Schlichting, Idempotent completion of triangulated categories, J. Algebra {\bf 236} (2001), no.~2, 819--834.

\bibitem[Bal]{Bal} P. Balmer, Separability and triangulated categories, Adv. Math. {\bf 226} (2011), no.~5, 4352--4372.

\bibitem[BTS1]{BTS1} R. Bennett-Tennenhaus and A. Shah, Transport of structure in higher homological algebra, J. Algebra {\bf 574} (2021), 514--549.

\bibitem[BTS3]{BTS3} R. Bennett-Tennenhaus et al., The category of extensions and a characterisation of $n$-exangulated functors, Math. Z. {\bf 305} (2023), no.~3, Paper No. 44, 37 pp.

\bibitem[BTS2]{BTS2} R. Bennett-Tennenhaus et al., Tensor extriangulated categories, J. Algebra {\bf 685} (2026), 361--405.

\bibitem[CCR]{CCR} J.~M. Chen, X.-W. Chen and S. Ruan, The dual actions, equivariant autoequivalences and stable tilting objects, Ann. Inst. Fourier (Grenoble) {\bf 70} (2020), no.~6, 2677--2736.

\bibitem[Del]{Del} P. Deligne, Action du groupe des tresses sur une cat\'egorie, Invent. Math. {\bf 128} (1997), no.~1, 159--175.

\bibitem[DGNO]{DGNO} V. Drinfeld, S. Gelaki, D. Nikshych and V. Ostrik, On braided fusion categories. I, Selecta Math. (N.S.) {\bf 16} (2010), no.~1, 1--119.

\bibitem[EM]{EM} S. Eilenberg and J.~C. Moore, Adjoint functors and triples, Illinois J. Math. {\bf 9} (1965), 381--398.

\bibitem[Ela]{Ela} A. Elagin, On equivariant triangulated categories, https://arxiv.org/abs/1403.7027v2, 2014.

\bibitem[HL]{HL} P. He and B. Le, From Pre-triangulation to Triangulation: Obstructions and Exact Lifting, https://arxiv.org/abs/2609.08684.

\bibitem[KLW]{KLW} X. Kong, Z.~Q. Lin and M.~X. Wang, The (ET4) axiom for extriangulated categories, Comm. Algebra {\bf 52} (2024), no.~7, 2724--2736.

\bibitem[Msa]{Msa} D. Msapato, The Karoubi envelope and weak idempotent completion of an extriangulated category, Appl. Categ. Structures {\bf 30} (2022), 499--535.

\bibitem[MsaC]{MsaC} D. Msapato, Correction to: The Karoubi envelope and weak idempotent completion of an extriangulated category, Appl. Categ. Structures {\bf 30} (2022), 537--541.

\bibitem[NP]{NP}
H.~Nakaoka, Y.~Palu, \emph{Extriangulated categories, Hovey twin cotorsion pairs and model structures}, Cah. Topol. G\'eom. Diff\'er. Cat\'eg. {\bf 60} (2019), no.~2, 117--193.

\bibitem[Raf]{Raf} M.~D. Rafael, Separable functors revisited, Comm. Algebra {\bf 18} (1990), no.~5, 1445--1459.

\bibitem[RR]{RR} I. Reiten and C. Riedtmann, Skew group algebras in the representation theory of Artin algebras, J. Algebra {\bf 92} (1985), no.~1, 224--282.

\bibitem[Sun]{Sun} C. Sun, A note on equivariantization of additive categories and triangulated categories, J. Algebra {\bf 534} (2019), 483--530.

\bibitem[WWZZ]{WWZZ} L. Wang, J. Q. Wei, H. C. Zhang and T. W. Zhao, Idempotent completion of extriangulated categories, J. Algebra Appl. {\bf 22} (2023), no.~4, Paper No. 2350095, 22 pp.

\bibitem[Wei]{Wei} C.~A. Weibel, {\it An introduction to homological algebra}, Cambridge Studies in Advanced Mathematics, 38, Cambridge Univ. Press, Cambridge, 1994.

\bibitem[Wu]{Wu} Y. Wu, Group actions on relative cluster categories and Higgs categories, Nagoya Math. J. {\bf 261} (2026), Paper No. e32, 38 pp.

\end{thebibliography}
\end{document}